\documentclass[12pt,reqno,a4paper]{article}
\usepackage{mathtools}
\usepackage{enumerate}
\usepackage{comment}
\usepackage{graphicx} 
\usepackage{amsmath,amssymb,amsfonts,amsthm}
\usepackage{xcolor}
\usepackage[
    inner=2.3cm,
    outer=2.3cm,
    top=2.7cm,
    marginparwidth=2.5cm,
    marginparsep=0.1cm
    ]
    {geometry}
\allowdisplaybreaks

\newcommand{\ve}{\varepsilon}
\newcommand\cL{{\mathcal L}}
\newcommand\bP{{\mathbb P}}
\newcommand\cC{{\mathcal C}}

\newtheoremstyle{special}%
{}%
{}%
{}%
{}%
{\scshape}%
{.}%
{.5em}%
{}
\newtheorem{theorem}{Theorem}

\newtheorem{lemma}[theorem]{Lemma}
\newtheorem{corollary}[theorem]{Corollary}
\newtheorem{proposition}[theorem]{Proposition}
\newtheorem{remark}[theorem]{Remark}

\begin{document}

\title{Quenched linear response for random LSV maps with summable and nonsummable decay of correlations}
\author{Davor Dragi\v cevi\' c
\thanks{Faculty of Mathematics, University of Rijeka, Radmile Matej\v ci\' c 2, 51000 Rijeka, Croatia.\\ Email: ddragicevic@math.uniri.hr}
\and
Juho Lepp{\"a}nen \thanks{Department of Mathematics, Tokai University, Kanagawa 259-1292, Japan\\ Email: leppanen.juho.heikki.g@tokai.ac.jp}
}

\maketitle

\begin{abstract}
	We establish quenched linear response for random compositions of intermittent Liverani--Saussol--Vaienti maps whose parameters lie in a compact subinterval of $(0,1)$, without assuming any mixing properties of the base dynamics. We prove that the random 
	equivariant densities are differentiable with respect to perturbations of the parameters in the $L^1$ norm, uniformly over the realizations of the randomness. In particular, our result applies to parameters in $[1/2,1)$, where the maps have nonsummable decay of correlations. This extends the quenched linear response result of Dragi\v cevi\'c et al. (J. Lond. Math. Soc. 111 (2025), e70150), which required the parameters to 
	lie in a compact subinterval of $(0, 1/2)$.
\end{abstract}

\vspace{3mm}

\vspace{2mm}


\section{Introduction}

Intermittent maps constitute an important class of nonuniformly expanding dynamical systems that have been studied in the physics literature in connection with transitions to turbulence \cite{PM80}, slow decay of correlations \cite{GH85}, and anomalous diffusion \cite{P91}. A characteristic feature of these systems is the coexistence of chaotic regions and regular regions in which trajectories can spend long periods of time before returning to the chaotic region.
A prototypical example is the family of interval maps introduced by Liverani, Saussol and Vaienti~\cite{LSV}, henceforth referred to as LSV maps. These are interval maps $T_\alpha : [0,1] \to [0,1]$ depending on a parameter $\alpha > 0$, which are expanding except at a single neutral fixed point at the origin. The parameter $\alpha$ governs the “strength of the intermittency'':
the larger the value of $\alpha$, the longer it takes for a trajectory to escape a small neighborhood of the origin due to the effect of the neutral fixed point.
For $\alpha \in (0,1)$, the map admits a unique ergodic absolutely continuous invariant probability measures. Correlations associated to H\"older continuous observables decay at the rate $n^{1-1/\alpha}$, which is nonsummable when $\alpha \in [1/2,1)$.
We refer to~\cite{Alves20} for a broader account of the statistical properties of nonuniformly hyperbolic systems.

An important problem in the ergodic theory of dynamical systems is to understand the dependence of their physical measures on the underlying dynamics. Statistical stability concerns the continuity of these measures under perturbations, whereas linear response concerns their differentiability and the identification of the corresponding derivative. The rigorous study of linear response was initiated by Ruelle~\cite{Ruelle97} and has since been extended to numerous classes of dynamical systems. In the uniformly hyperbolic setting, the theory includes the differentiability of SRB measures for diffeomorphisms and flows~\cite{Ruelle97,Ruelle08,BL07,GL06}. Dolgopyat~\cite{D04} established linear response in a partially
hyperbolic setting. Abstract perturbation methods for transfer operators and fixed points have also played an important role in the development of the theory~\cite{KL99,S18}. In contrast, for piecewise expanding interval maps, differentiability can fail even in the presence of exponential mixing. In this setting,
Baladi~\cite{B07} and Baladi and Smania~\cite{BS08} showed that the existence of linear response depends
on the direction of the perturbation.
For smooth unimodal maps, the dependence of physical measures on the parameter is likewise delicate; see Baladi, Benedicks and Schnellmann~\cite{BBS15}. We refer to Baladi's survey~\cite{B14} and monograph~\cite{B18} for a broader discussion of the theory, including mechanisms responsible for the failure of linear response.

For intermittent maps, the presence of a neutral fixed point prevents the direct application of spectral perturbation methods developed for uniformly expanding systems. Nevertheless, for deterministic LSV maps, linear response was established independently by Baladi and Todd~\cite{BT16}, Bahsoun and Saussol~\cite{BS16}, and Korepanov~\cite{K16}. The first of these works relies on invariant cones, while the latter two employ inducing techniques. These works establish linear response for parameters $\alpha\in(0,1)$, thus covering also the regime of nonsummable decay of correlations. The cone approach of Baladi and Todd has been further developed in~\cite{L24,E26} to establish linear response for other classes of intermittent maps.

The purpose of the present paper is to establish quenched linear response for random LSV maps with parameters uniformly bounded away from $0$ and $1$.
More precisely, let $(\Omega,\mathcal F,\mathbb P,\sigma)$ be an invertible ergodic probability-preserving system, and let $\beta,\delta\colon\Omega\to[0,1]$ be measurable functions. For $\varepsilon$ in a neighborhood of zero, we consider the random LSV maps
\[
T_{\omega,\varepsilon}=T_{\beta(\omega)+\varepsilon\delta(\omega)},
\]
where the perturbed parameters satisfy
\begin{align}\label{eq:perturb}
0<\underline\beta\leq \beta(\omega)+\varepsilon\delta(\omega)
\leq\overline\beta<1.
\end{align}
The random dynamics is generated by successive compositions of the maps $T_{\sigma^j\omega,\varepsilon}$, $j\geq0$. In this setting, the results of~\cite{DGTS25} yield a unique random absolutely continuous invariant probability measure, represented by a measurable family $(\mu_{\omega,\varepsilon})_{\omega\in\Omega}$ of probability measures satisfying
\[
(T_{\omega,\varepsilon})_*\mu_{\omega,\varepsilon}
=\mu_{\sigma\omega,\varepsilon}
\]
for  every $\omega$. We write $h_{\omega,\varepsilon}$ for the density of $\mu_{\omega,\varepsilon}$ with respect to Lebesgue measure $m$.

Our main result (Theorem~\ref{thm:lr}) asserts that there exists a measurable family $(\hat h_\omega)_{\omega\in\Omega}$ of integrable functions such that
\[
\lim_{\varepsilon\to0}\sup_{\omega\in\Omega}
\left\|\frac{h_{\omega,\varepsilon}-h_{\omega,0}}{\varepsilon}
-\hat h_\omega\right\|_{L^1(m)}=0.
\]
In particular, for every bounded measurable observable $\varphi : [0,1] \to \mathbb{R}$, the map
\[
\varepsilon\longmapsto\int_0^1\varphi\,d\mu_{\omega,\varepsilon}
\]
is differentiable at zero, with derivative $\int_0^1\varphi\hat h_\omega\,dm$. The convergence of the difference quotients is uniform in the realization of the randomness.  As an intermediate result, we establish a quantitative statistical stability estimate (Theorem~\ref{statisticalstability}).

\paragraph{Quenched linear response in random dynamics.}
In the random setting, one distinguishes between the response of stationary measures obtained by averaging over the randomness (annealed response) and the response of equivariant measures associated with individual realizations (quenched response). The latter problem has received considerable attention in recent years. Sedro and Rugh~\cite{SR21} developed a perturbation theory for transfer operator cocycles associated with uniformly expanding dynamics, obtaining regularity of characteristic exponents and equivariant densities. Dragi\v cevi\'c and Sedro~\cite{DS23} established statistical stability and linear response for random products of nearby Anosov diffeomorphisms, using anisotropic Banach spaces and perturbation estimates for the top Oseledets spaces of transfer operator cocycles. Dragi\v cevi\'c, Giulietti and Sedro~\cite{DGS23} subsequently treated smooth expanding-on-average cocycles, where uniform expansion along all realizations is no longer available. Crimmins and Nakano~\cite{CN24} developed a spectral approach to quenched linear and higher-order response, adapting deterministic spectral perturbation theory to random systems with suitable mixing properties, with applications to partially hyperbolic dynamics.

A further development is the effective quenched linear response theory of Dragi\v cevi\'c and Hafouta~\cite{DH26}, which provides quantitative estimates for classes of nonuniformly expanding random systems and allows one to deduce annealed response and differentiability of the variance in the central limit theorem. In their applications, suitable mixing assumptions on the base provide control of the random quantities occurring in the estimates. For random LSV maps, Dragi\v cevi\'c and Lepp\"anen~\cite{DL26} investigated the regularity of the variance in the quenched central limit theorem, building on the response theory in~\cite{DGTS25}. These developments illustrate both the importance of quenched response in its own right and its relevance to the perturbation of statistical limit laws. Finally, we also mention the recent work of Dragi\v cevi\'c and Hafouta~\cite{DH27}, in which they established both quenched and annealed linear response results for certain partially hyperbolic skew products in which the base map is allowed to change.


\paragraph{Comparison with previous quenched results.}
The present work is a continuation of the study of linear response for random and sequential intermittent maps undertaken by Dragi\v cevi\'c, Gonz\'alez-Tokman and Sedro~\cite{DGTS25}. For random LSV maps as in \eqref{eq:perturb}, they established existence and uniqueness of random absolutely continuous invariant probability measures for $\overline\beta<1$, and obtained statistical stability and quenched linear response under the additional restriction $\overline\beta<1/2$. Their proof of linear response follows the cone approach of~\cite{BT16,L24}, with substantial modifications required by the nonautonomous nature of the dynamics.
The derivative of the equivariant measures is expressed as a series involving iterates of transfer operators associated with the unperturbed dynamics. The convergence of this series was established using a uniform loss-of-memory estimate of order $n^{1-1/\overline\beta}$, which is summable precisely when $\overline\beta<1/2$. As explicitly pointed out in~\cite[Remark 17]{DGTS25}, the removal of this restriction was left unresolved by that approach.

We resolve this issue for bounded observables by establishing differentiability of the equivariant densities in $L^1(m)$ for every $\overline\beta<1$. In particular, the random compositions are allowed to contain maps with nonsummable decay of correlations.

\paragraph{Comparison with annealed linear response.}
A second motivation for the present work comes from the paper of Bahsoun, Ruziboev and Saussol~\cite{BRS20}, who established annealed linear response for a broad class of independently sampled random interval maps, including LSV maps. In their setting, the distribution of the randomly selected maps is perturbed, and the differentiability of the stationary density of the associated Markov process is studied. For LSV maps, their method uses an inducing scheme and an operator that recovers the stationary density of the original system by unfolding the stationary density of the induced system.
One of the main contributions of the present paper is to provide a quenched counterpart of the result for LSV maps in~\cite{BRS20}. Rather than studying the response of a single stationary density obtained by averaging over the randomness, we establish differentiability of the equivariant densities for individual realizations. Moreover, our result applies to arbitrary invertible ergodic probability-preserving base maps, without any mixing assumptions.

To make the relationship with~\cite{BRS20} precise, suppose that the base map is a two-sided Bernoulli shift and
that $\beta$ and $\delta$ depend only on the zeroth coordinate.
Then the parameters of the successive maps 
$T_{\sigma^n \omega, \ve}$
are independent and
identically distributed, with a common distribution $\nu_\varepsilon$.
Since the equivariant density $h_{\omega,\varepsilon}$ depends only
on the past coordinates, its average
\[
\bar h_\varepsilon
=\int_\Omega h_{\omega,\varepsilon}\,d\mathbb P(\omega)
\]
is stationary for the averaged transfer operator
$\int\mathcal L_\alpha\,d\nu_\varepsilon(\alpha)$.
Our uniform quenched linear response result implies
\[
\lim_{\varepsilon\to0}\left\|
\frac{\bar h_\varepsilon-\bar h_0}{\varepsilon}
-\int_\Omega\hat h_\omega\,d\mathbb P(\omega)
\right\|_{L^1(m)}=0.
\]
Thus, annealed linear response follows by averaging in this setting.
The converse does not hold in general. However, the results of~\cite{BRS20} cover a broader class of interval maps and more general perturbations of the sampling distributions.

\paragraph{Outline of the approach.}
Our arguments combine ideas from inducing with quantitative estimates
for nonstationary intermittent dynamics. 
We introduce an operator $\mathcal{E}_\ve$ that unfolds functions
on $[1/2,1]$ to functions on $[0,1]$, and the transfer
operator $\mathcal{R}_\ve$ associated with the first-return map
of the skew product to $\Omega\times[1/2,1]$.
If $u^\varepsilon_\omega$ is the restriction of
$h_{\omega,\varepsilon}$ to $[1/2,1]$, then
\begin{align}\label{eq:identities}
h^\varepsilon=\mathcal E_\varepsilon u^\varepsilon,
\qquad
u^\varepsilon=\mathcal R_\varepsilon u^\varepsilon.
\end{align}
Estimates for compositions of inverse branches allow us to control
the parameter derivatives of both operators uniformly in $\omega$. Rather than invoking a spectral gap for a random induced system, we use these identities to reorganize the difference quotients of the original equivariant densities.

A key ingredient in the proof
is a faster rate of memory loss for suitably
regular functions, which follows from~\cite{KL21}. More precisely, if $f$ is a piecewise $C^1$
function of zero integral satisfying
$|f(x)|\leq Kx^{-s}$ and $|f'(x)|\leq Kx^{-s-1}$,
where $0\leq s\leq\overline\beta$, then
\[
\|\mathcal L_\omega^n f\|_{L^1(m)}
\leq Cn^{-(1-s)/\overline\beta}.
\]
In particular, for $s=0$ this gives a summable rate of memory
loss for every $\overline\beta<1$.

Using the identities \eqref{eq:identities} and a suitable centering procedure,
we express the derivative $\hat{h}_\omega$ in terms of functions to which this
faster rate applies. More precisely, we obtain a decomposition
of the form
\[
\hat h_\omega=C_\omega+
\sum_{n=0}^\infty
\mathcal L_{\sigma^{-n}\omega}^n F_{\sigma^{-n}\omega},
\]
where $C_\omega$ is an integrable correction term and
$F_\omega$ has zero integral, is uniformly bounded and has a piecewise derivative 
that satisfies$|F_\omega'(x)|\leq Cx^{-1}$.
Both terms are specified explicitly in the proof of
Theorem~\ref{thm:lr}. The series converges absolutely
in $L^1(m)$, uniformly in $\omega$, since its terms
decay at the summable rate $(n+1)^{-1/\overline\beta}$.
The crucial point is that this faster rate applies to the
functions $F_\omega$, even though the general rate of memory
loss for the random dynamical system
cannot be improved. This allows us to remove the
restriction $\overline\beta<1/2$.

\paragraph{Organization of the paper.}
The paper is organized as follows. Section~\ref{sec:prelim}
introduces the random dynamical systems under consideration
and recalls the necessary results on equivariant densities
and transfer operators. Section~3 establishes quantitative
statistical stability. Section~4 is devoted to linear response:
we first derive estimates for inverse branches and the faster
loss-of-memory bound, then introduce the operators
$\mathcal E_\varepsilon$ and $\mathcal R_\varepsilon$
and establish their regularity properties, and finally
combine these ingredients to prove the main theorem.

\paragraph{\textbf{Convention.}} Throughout this paper, $C$ and $D$ will denote positive constants whose precise values may change from one appearance to the next. Dependence on parameters such as $\alpha$ will be indicated with subscripts, e.g. $C=C_\alpha$, as needed.

\section{Preliminaries}\label{sec:prelim}

Throughout this paper, $(\Omega, \mathcal F, \mathbb P)$ is an arbitrary probability space equipped with an invertible $\mathbb P$-preserving transformation $\sigma \colon \Omega \to \Omega$. We assume that $\bP$ is ergodic.
 Moreover, $m$ will denote the Lebesgue measure on the unit interval $[0, 1]$. We recall that for each $\alpha \in (0, 1)$ the associated Liverani-Saussol-Vaienti (LSV) map (introduced in~\cite{LSV}) is given by 
\[
T_\alpha(x)=\begin{cases}
	x(1+2^\alpha x^\alpha) & 0\le x<\frac 1 2 \\
	2x-1 & \frac 1 2 \le x\le 1.
\end{cases}
\]

Let $\beta : \Omega \to [0,1]$ and $\delta : \Omega \to [0,1]$ be measurable maps.
For any $\ve \in \mathbb{R}$ we define
$$
	\beta_\varepsilon(\omega)=\beta(\omega)+\varepsilon\delta(\omega).
$$
We fix $\ve_0 \in (0,1)$ and assume that
\begin{align*}
	0 < \underline{\beta} \le \beta_\ve(\omega) \le \overline{\beta} < 1,
\end{align*}
whenever $\omega \in \Omega$ 
and $|\ve| \le \ve_0$. We write 
$$
T_{ \omega, \ve } = T_{ \beta_\ve(\omega) }, \quad T_{\omega} = T_{\omega, 0}.
$$

Let $\ell_\alpha : [0, 1/2] \to [0,1]$ be the left branch of $T_\alpha$ defined by
\begin{align*}
	\ell_\alpha(t)=t(1+(2t)^\alpha).
\end{align*}
We write $g_\alpha = \ell_\alpha^{-1} : [0,1] \to [0,1/2]$ for the inverse function. Moreover,
we denote
$$
g_{\omega, \ve} = g_{  \beta_\ve(\omega)  }.
$$
Note that 
\[
g_\alpha'(x)=
\frac{1}{1+(1+\alpha)(2g_\alpha(x))^\alpha}.
\]

We write $\cL_{\omega,\varepsilon} = \cL_{ \beta_\ve(\omega) }$  and 
$\cL_{\omega} = \cL_{\omega, 0}$
where
$\cL_\alpha$ is the transfer operator of $T_\alpha$ with respect to $m$.
That is, for $f \in L^1(m)$ and $x \in [0,1]$, 
\[
\cL_{\alpha}f(x)
=g_{\alpha}'(x)f(g_{\alpha}(x))
+\tfrac12 f((1+x)/2).
\]
We denote random compositions of maps and transfer operators by
\begin{align*}
	T_{\omega, \ve }^n = T_{ \sigma^{n-1} \omega, \ve } \circ \ldots \circ T_{\sigma \omega, \ve } \circ T_{ \omega, \ve }, \quad 
	\cL_{\omega,\varepsilon}^{n}
	=\cL_{\sigma^{n-1}\omega,\varepsilon}\circ \ldots \circ \cL_{ \sigma\omega,\varepsilon}  \cL_{\omega,\varepsilon},
	\quad n\ge1.
\end{align*}
We also adopt the conventions that 
\begin{align*}
	T_{\omega, \ve}^0 = \text{id}_{[0,1]}, \quad \cL_{\omega, \ve}^0 = \text{id}_{ L^1(m) }.
\end{align*}

It is proved in~\cite[Proposition 9]{DGTS25} that for each $\ve$ with $|\ve|\le \ve_0$,
the cocycle of maps $(T_{\omega, \ve})_{\omega \in \Omega}$ admits a unique random a.c.i.m $\mu_\ve$ on $\Omega \times [0, 1]$, which can be identified with a family of probability measures $(\mu_{\omega, \ve})_{\omega \in \Omega}$ on $[0, 1]$ such that
\begin{align}\label{eq:acim}
T_{\omega, \ve}^*\mu_{\omega, \ve}=\mu_{\sigma \omega, \ve} \quad \text{for every $\omega \in \Omega$.}
\end{align}
Moreover, $d\mu_{\omega, \ve}=h_{\omega, \ve} \, dm$ with $h_{\omega, \ve} \in \mathcal C_*\cap \mathcal C_2$ for some $a>1$, where $\mathcal C_*=\mathcal C_*(\overline{\beta}, a)$ and $\mathcal C_2=\mathcal C_2(b_1, b_2)$ are cones as in~\cite[Section 2.2]{DGTS25}, that is $\mathcal C_*(\alpha, a)$ consists of  $\phi \in C^0(0, 1]\cap L^1(m)$ such that $\phi \ge 0$, $\phi$ decreasing, $X^{\alpha+1}\phi$ increasing (where $X$ denotes the identity map), and 
\[
\int_0^x \phi (t)\, dt\le ax^{1-\alpha}\int_0^1 \phi (t)\, dt \quad x\in (0, 1].
\]
Moreover, $\mathcal C_2$ consists of all $\phi \in C^2(0, 1]$ so that
\begin{equation}\label{conecondition}
\phi (x)\ge 0, \quad |\phi'(x)| \le \frac{b_1}{x}\phi(x) \quad \text{and} \quad |\phi''(x)| \le \frac{b_2}{x^2}\phi(x), \quad x\in (0, 1].
\end{equation}
We stress that the parameters $a$, $b_1$ and $b_2$ depend only on $\alpha$. 

Note that \eqref{eq:acim} is equivalent to
\begin{align}\label{eq:equivariant}
    \cL_{\omega, \ve}h_{\omega, \ve} = h_{ \sigma \omega, \ve } \quad \text{for every $\omega \in \Omega$.}
\end{align}
In the sequel, we will write  $
h_\omega = h_{\omega, 0}$ and $\mu_{\omega} = \mu_{\omega, 0}$.

\begin{remark}\label{rem1}
	If $f\in\mathcal C_\star(\alpha, a)$ and $\int_0^1 f\,dm=1$, then
\begin{equation}\label{eq:ss-density-bound}
	0\le f(x)\le a x^{-\alpha}.
\end{equation}
Indeed, monotonicity gives
\[
xf(x)\le\int_0^x f(t)\,dt\le a x^{1-\alpha}.
\]
If, in addition, $f\in C^1((0,1])$, then for all $x \in (0,1]$, 
\begin{equation}\label{eq:ss-derivative-bound}
	|f'(x)|\le\frac{\alpha+1}{x}f(x).
\end{equation}
\end{remark}


Next, we recall from \cite{KL21} the following result concerning the polynomial rate of memory loss
for initial densities in the cone $\cC_*$.

\begin{proposition}
There exists a constant $C > 0$ depending only on 
$\overline{\beta}, \underline{\beta}$ such that, for any 
sequence $\gamma_1, \ldots, \gamma_n \in [ \underline{\beta}, \overline{\beta} ]$
and for any $f,g \in \cC_*$ with $\int f \, dm = \int g \, dm$,
\begin{equation}\label{eq:ml}
	\| \cL_{\gamma_n}\cdots
	\cL_{\gamma_1}(f-g)\|_{L^1(m)}
	\le
	C(\|f\|_{L^1(m)}+\|g\|_{L^1(m)})n^{ 1 - 1 / \overline{\beta} }.
\end{equation}
\end{proposition}

We will also need the following $L^1$ perturbation bound for the transfer
operators, which is a straightforward consequence of results established in
\cite{BT16,DGTS25}.

\begin{proposition} 
There exists a constant $C > 0$ depending only on $\overline{\beta}, \underline{\beta}$
such that, for every
	$f\in\mathcal C_*\cap C^1((0,1])$ 
    with $\int_0^1 f \, dm = 1$
    and every
	$\gamma,\eta \in  [ \underline{\beta}, \overline{\beta}  ] $,
	\begin{equation}\label{eq:ss-one-step}
		\|(\mathcal L_\gamma-\mathcal L_\eta)f\|_{L^1(m)}
		\le C|\gamma-\eta|.
	\end{equation}
\end{proposition}

\begin{proof} For $\gamma,\eta \in  [ \underline{\beta}, \overline{\beta}  ] $ and $x \in (0,1]$,
$$
(\mathcal L_\gamma-\mathcal L_\eta)f(x) = \int_{\eta}^\gamma \partial_\alpha \cL_\alpha f(x) \, d \alpha.
$$
Furthermore, it follows from  \cite[equations (2.31) and (2.32)]{BT16} and \cite[equation (19)]{DGTS25}
that 
\begin{align*}
	|  \partial_\alpha \cL_\alpha f(x)   | \le C x^{ \alpha - \overline{\beta} } ( 1 - \log x ).
\end{align*}
Since 
$$
\int_0^1 x^{ \alpha - \overline{\beta} } ( 1 - \log x ) \, dx < \infty, 
$$
we obtain \eqref{eq:ss-one-step}.
\end{proof}

\section{Statistical stability}

We consider the setup introduced in Section \ref{sec:prelim}.
The following is our quenched statistical stability result. It generalizes~\cite[Theorem 13]{DGTS25} where it was assumed that $\overline{\beta}< \frac 12$.
\begin{theorem}\label{statisticalstability}
	There exists a constant $C > 0$ depending only on $\overline{\beta}, \underline{\beta}$
	such that
	\[
	\sup_{\omega\in\Omega}
	\|h_{ \omega, \ve } -h_\omega \|_{L^1(m)}
	\le C|\varepsilon|^{\,1-\overline{\beta}},
	\]
	whenever $|\ve| \le \ve_0$.
\end{theorem}

\begin{proof}	
	Set
	\[
	p_{\omega, \ve, n}
	=
	\mathcal L_{\sigma^{-n}\omega, \ve }^{n}\mathbf 1.
	\]
	For $n \in \mathbb{N}$, we decompose
	$$
	\|h_{ \omega, \ve } -h_\omega \|_{L^1(m)}
	\le \| h_{\omega, \ve} - p_{\omega, \ve, n} \|_{L^1(m)}
	+ \| p_{\omega, \ve, n} - p_{\omega, 0, n}  \|_{L^1(m)}
	+ \| p_{\omega, 0, n} - h_\omega \|_{ L^1(m) }.
	$$ 
	Using the equivariance property \eqref{eq:equivariant}, we have 
	\begin{align*}
		h_{\omega, \ve} - p_{\omega, \ve, n} = \mathcal L_{\sigma^{-n}\omega, \ve}^{n} ( h_{ \sigma^{-n} \omega , \ve}  - \mathbf{1} ).
	\end{align*}
	Since $\mathbf{1} \in \cC_*$ and $h_{\omega, \ve} \in \cC_*$ for  $\omega \in \Omega$,
	by applying \eqref{eq:ml} we obtain
	\[
	\| h_{\omega, \ve} - p_{\omega, \ve, n} \|_{L^1(m)} + \| p_{\omega, 0, n} - h_\omega \|_{ L^1(m) }
	\le C n^{ 1 - 1 / \overline{\beta}  }.
	\]
		
	Next, we define
	\[
	A_j = \cL_{\sigma^{j-n}\omega, \ve },
	\qquad
	B_j = \cL_{\sigma^{j-n}\omega,0},
	\qquad 0\le j\le n-1.
	\]
	We have the telescoping identity
	\[
		p_{\omega, \ve, n} - 	p_{\omega, 0,n}
		= 
	A_{n-1}\cdots A_0\mathbf 1 -B_{n-1}\cdots B_0\mathbf 1
	=
	\sum_{j=0}^{n-1}
	A_{n-1}\cdots A_{j+1}
	(A_j-B_j)
	B_{j-1}\cdots B_0 \mathbf 1 ,
	\]
	with empty products of operators interpreted as the identity operator.
	Since 
	\[
	f_j:=B_{j-1}\cdots B_0\mathbf 1 \in \cC_*, 
	\]
	\eqref{eq:ss-one-step} implies
	\[
	\|(A_j-B_j)f_j\|_{L^1(m)}\le C |\varepsilon|.
	\]
	Using $L^1$ contraction for the remaining operators yields the upper bound
	\begin{equation*}
		\|
		p_{\omega, \ve, n} - 	p_{\omega, 0, n}
		\|_{L^1(m)}
		\le C n|\varepsilon|.
	\end{equation*}
	Therefore,
	\[
	\|h_{ \omega, \ve } -h_{\omega } \|_{L^1(m)}
	\le C(n^{1 - 1 / \overline{\beta} }+n|\varepsilon| ).
	\]
	Choosing
	\[
	n=\lceil |\varepsilon|^{- \overline\beta }\rceil
	\]
	implies the desired bound.
\end{proof}

\section{Linear response}
The following is our quenched linear response result. Again, it extends~\cite[Theorem 14]{DGTS25} where it was assumed that $\overline{\beta}<\frac 1 2$.
\begin{theorem}\label{thm:lr}
    There exists a measurable map $\omega \mapsto \hat h_\omega \in L^1(m)$ such that 
    \[
    \sup_{\omega \in \Omega}\left \|\frac{h_{\omega, \varepsilon}-h_\omega}{\varepsilon}-\hat h_\omega \right \|_{L^1(m)} \to 0 \quad \text{when $\varepsilon \to 0$.}
    \]
\end{theorem}

\begin{remark}\label{rem:sequential-response}
The ergodicity assumption on $\mathbb P$ is used only to ensure that the linear response problem is well posed in terms of the unique absolutely continuous invariant probability measure of the skew product (see~\cite[Proposition 9]{DGTS25}). The analytical arguments establishing Theorem~\ref{thm:lr} do not use ergodicity. In fact, they apply to the nonautonomous (sequential) setting considered in~\cite[Section 4.1]{DGTS25}. More precisely, let $(\beta_k)_{k\in\mathbb Z}$ and $(\delta_k)_{k\in\mathbb Z}$ be sequences with $\delta_k\in[0,1]$ and
\[
 0<\underline\beta\leq\beta_k+\varepsilon\delta_k\leq\overline\beta<1,
 \qquad k\in\mathbb Z,\quad |\varepsilon|\leq\varepsilon_0.
\]
Writing $\mathcal L_{k,\varepsilon}$ for the transfer operator of $T_{\beta_k+\varepsilon\delta_k}$, we consider the canonical sequential equivariant densities
\[
 h_{k,\varepsilon}=\lim_{n\to\infty}
 \mathcal L_{k-1,\varepsilon}\circ\cdots\circ
 \mathcal L_{k-n,\varepsilon}\mathbf 1,
\]
where the limit is taken in $L^1(m)$. By~\cite[Proposition 23]{DGTS25}, these are the unique normalized equivariant densities in the common invariant cone $\mathcal C_*$ and correspond to the sequential SRB state in the sense of Ruelle. This choice is essential, since equivariance alone does not determine a unique sequence of $L^1$ densities (see~\cite[Proposition 24]{DGTS25}). Replacing $\omega$ by $k$ and $\sigma$ by the shift $k\mapsto k+1$ throughout the proof below gives a sequence $(\hat h_k)_{k\in\mathbb Z}$ in $L^1(m)$ such that
\[
 \lim_{\varepsilon\to0}\sup_{k\in\mathbb Z}
 \left\|\frac{h_{k,\varepsilon}-h_{k,0}}{\varepsilon}-\hat h_k\right\|_{L^1(m)}=0.
\]
Indeed, all the estimates used in the proof are uniform in the sequence of maps, depending only on the prescribed parameter bounds (and on the indicated norms of the functions to which they are applied). Thus, Theorem~\ref{thm:lr} also extends the sequential linear response result of~\cite[Theorem 25]{DGTS25} to the full range $\overline\beta<1$.
\end{remark}

The uniformity in $\omega$ in Theorem~\ref{thm:lr} immediately yields the following annealed linear response result.

\begin{corollary}\label{cor:annealed-response}
Under the assumptions of Theorem~\ref{thm:lr}, let
\[
 \bar h_\varepsilon=\int_\Omega h_{\omega,\varepsilon}\,d\mathbb P(\omega),
 \qquad
 \bar{\hat h}=\int_\Omega\hat h_\omega\,d\mathbb P(\omega).
\]
Then
\[
 \lim_{\varepsilon\to0}
 \left\|\frac{\bar h_\varepsilon-\bar h_0}{\varepsilon}-\bar{\hat h}\right\|_{L^1(m)}=0.
\]
Moreover, for every $\Psi\in L^\infty(\mathbb P\times m)$,
\[
 \left.\frac{d}{d\varepsilon}\int_{\Omega\times[0,1]}
 \Psi\,d\mu_\varepsilon\right|_{\varepsilon=0}
 =\int_\Omega\int_0^1\Psi(\omega,x)\hat h_\omega(x)\,dm(x)\,d\mathbb P(\omega).
\]
\end{corollary}
\begin{proof}
We have
\begin{align*}
 \left\|\frac{\bar h_\varepsilon-\bar h_0}{\varepsilon}-\bar{\hat h}\right\|_{L^1(m)}
 &\leq\int_\Omega\left\|\frac{h_{\omega,\varepsilon}-h_\omega}{\varepsilon}-\hat h_\omega\right\|_{L^1(m)}\,d\mathbb P(\omega)\\
 &\leq\sup_{\omega\in\Omega}\left\|\frac{h_{\omega,\varepsilon}-h_\omega}{\varepsilon}-\hat h_\omega\right\|_{L^1(m)}\to0.
\end{align*}
The second assertion follows by bounding the absolute value of the error in the corresponding difference quotient by $\|\Psi\|_{L^\infty(\mathbb P\times m)}$ times the same supremum.
\end{proof}

\begin{remark}\label{rem:annealed-BRS}
Corollary~\ref{cor:annealed-response} recovers the annealed $L^1$ linear response conclusion of Bahsoun, Ruziboev and Saussol~\cite{BRS20} for random LSV maps and the parameter perturbations covered by our assumptions. Indeed, suppose that the base is a two-sided Bernoulli shift and that $\beta$ and $\delta$ depend only on the zeroth coordinate. Let $\nu_\varepsilon=(\beta+\varepsilon\delta)_*\mathbb P$ and denote by $P_\varepsilon$ the averaged transfer operator
\[
 P_\varepsilon f=\int\mathcal L_\alpha f\,d\nu_\varepsilon(\alpha).
\]
Since the canonical density $h_{\omega,\varepsilon}$ depends only on the strictly negative coordinates of $\omega$, it is independent of the current parameter $\beta_\varepsilon(\omega)$. Thus, equivariance and invariance of $\mathbb P$ give
\begin{align*}
 \bar h_\varepsilon
 &=\int_\Omega h_{\sigma\omega,\varepsilon}\,d\mathbb P(\omega)
 =\int_\Omega\mathcal L_{\omega,\varepsilon}h_{\omega,\varepsilon}\,d\mathbb P(\omega)
 =P_\varepsilon\bar h_\varepsilon.
\end{align*}
In particular, $\bar h_\varepsilon$ is the stationary probability density of the i.i.d. random system, and Corollary~\ref{cor:annealed-response} establishes its differentiability in $L^1(m)$. We stress that the corollary itself is not restricted to the i.i.d. case: it applies to arbitrary invertible ergodic driving systems, including those with dependent parameters and without mixing. In the dependent case, $\bar h_\varepsilon$ is the marginal density of the invariant measure of the skew product, and need not be stationary for the operator obtained by averaging the individual transfer operators against the one-time parameter distribution. On the other hand, our perturbation model does not cover all perturbations of sampling distributions or all classes of maps treated in~\cite{BRS20}.
\end{remark}

To prove Theorem~\ref{thm:lr}, we need to establish several auxiliary results.
\subsection{Technical estimates}
For $x \in [0,1]$, $n \ge 1$ and $|\ve| \le \ve_0$, define $z_{\omega,0,\varepsilon}(x) = x$ and 
$$
z_{\omega,n,\ve}(x) = (  \ell_{ \sigma^{-1} \omega, \ve } \circ \ldots \circ \ell_{ \sigma^{-n} \omega, \ve }  )^{-1}(x)
= g_{ \sigma^{-n} \omega, \ve } \circ \ldots \circ g_{ \sigma^{-1} \omega, \ve }(x).
$$
Thus, $z_{\omega,n,\ve}$ is the preimage of $x$ by the leftmost branch of $T_{ \sigma^{-n} \omega, \ve }^n$.

For brevity, given $\omega \in \Omega$ and $|\ve| \le \ve_0$, for $n \in \mathbb{N}_0$ we write 
$$
\gamma_n = \beta_\ve( \sigma^{-n} \omega ), \quad g_n = g_{  \gamma_n }, \quad z_{n} = z_{\omega, n, \ve}.
$$
Then, for $n \in \mathbb{N}$ we have
$$
z_n(x) = (g_n \circ \ldots \circ g_1)(x)
$$
and 
$$
z_{n-1} = \ell_{ \gamma_n }( z_n  ) = z_n ( 1 +  (2 z_n)^{ \gamma_n } ).
$$

\paragraph{Convention.}
For a function $f(x,\omega,\ve)$, primes denote partial derivatives
with respect to $x$, and dots denote partial derivatives with respect
to $\ve$. Thus
\[
f'(x,\omega,\ve)=\partial_x f(x,\omega,\ve),
\qquad
\dot f(x,\omega,\ve)=\partial_{\ve} f(x,\omega,\ve).
\]

The following lemma establishes estimates that correspond to those in
\cite[Section 5.1]{K16}
in the stationary case.

\begin{lemma}\label{lem:zn_estimates}
	For $x \in (0,1]$ and $n \in \mathbb{N}_0$, let 
	\[
	\Lambda_n(x)=1+|\log x|+\log(n+1).
	\]
	There exist constants $c,C > 0$ such that
	the following bounds hold whenever
	$\omega \in \Omega$, $|\ve| \le \ve_0$, $x \in (0,1]$ and
	$n\in\mathbb{N}$:
	\begin{align}
		c(x^{-  \underline{\beta}  }+n)^{-1/  \underline{\beta}  } &\le z_n(x)
		\le C(x^{- \overline{\beta} }+n)^{-1/  \overline{ \beta }  }, \label{eq:comparison_zn}\\
		0&<z_n'(x)\le z_n(x)/x\le1 \label{eq:zn_prime}
		\\
		|z_n''(x)/z_n'(x)| &\le C/x,\label{eq:distortion}\\
		|\dot z_n/z_n|&\le C\Lambda_n,\label{eq:zdot}\\
		|\dot z_n'/z_n'|&\le C\Lambda_n^2, 
		\label{eq:dotprime}
		\\
		\left|\partial_x(\dot z_n'/z_n')\right|
		&\le Cx^{-1}\Lambda_n^2.\label{eq:jacdot}
	\end{align}
	In addition,
	\begin{align}
		\sup_{y \in  [1/2,1] }z_n'(y)&\le C(n+1)^{-1/ \overline{\beta} },\label{eq:Yjac}\\
		\sum_{n=0}^\infty z_n'(x)&\le C x^{  -\overline{ \beta }  } ,
		\label{eq:sumjac}\\
		\int_0^{1/2} z_n'(x)\Lambda_n(x)^2\,dx
		&\le C(n+1)^{-1/ \overline{\beta} }(1+\log(n+1))^2.\label{eq:weightedjac}
	\end{align}
\end{lemma}
\begin{proof}
	Set
	\[
	t_j=(2z_j)^{\gamma_j},\quad
	d_j=1+(1+\gamma_j)t_j,\quad
	A_j=\frac{1+t_j}{d_j}.
	\]
	Then 
	\begin{align}\label{eq:recursive_zj}
		z_{j-1}&=z_j(1+t_j)
	\end{align}
	and 
	\begin{align*}
	\quad 0<t_j\le1, \quad 
	(2z_j)^{ \overline{ \beta } } \le t_j\le(2z_j)^{ \underline{ \beta } }.
	\end{align*}
	Using \eqref{eq:recursive_zj} and 
	\begin{align}\label{eq:compare}
	D_s t \le 1 - (1 + t)^{ - s } \le C_s t, \quad t \in [0,1],
	\end{align}
	we have 
	\begin{align*}
		z_j^{ - \overline{ \beta }  } - z_{ j - 1 }^{  - \overline{ \beta }  }
		= z_j^{  - \overline{\beta} } (  1 - (1 + t_j)^{ - \overline{\beta} }  )
		\ge C z_j^{  - \overline{\beta} }  t_j 
		= C 2^{ \gamma_j }  z_j^{  \gamma_j -  \overline{\beta}  } \ge C > 0.
	\end{align*}
	Therefore,
	$$
	n \le C \sum_{j=1}^n (    z_j^{ - \overline{ \beta }  } - z_{ j - 1 }^{  - \overline{ \beta }  }  )
	= z_n^{ - \overline{\beta} } - x^{ - \overline{\beta} }.
	$$
	This implies 
	$$
	z_n \le C(x^{- \overline{\beta} }+n)^{-1/  \overline{ \beta }  }.
	$$
	Similarly, using the second inequality in \eqref{eq:compare} we find that 
	$$
	z_j^{ - \underline{ \beta }  } - z_{ j - 1 }^{  - \underline{ \beta }  } \le C,
	$$
	which leads to 
	$$
	(x^{-  \underline{\beta}  }+n)^{-1/  \underline{\beta}  } \le C z_n(x).
	$$
	This proves \eqref{eq:comparison_zn}.
	
	Next, set $w_0 = 1/x$ and
	\begin{align*}
	w_j = \frac{ z_j' }{ z_j }, \quad j \ge 1.
	\end{align*}
    Differentiating \eqref{eq:recursive_zj} gives
    \begin{align}\label{eq:rel_zn_dn}
    z_{j-1}' = z_j' d_j.
    \end{align}
    Since $A_j \le 1$, we have
    $$
    w_j = A_j w_{j-1} \le w_{j - 1},
    $$
    which implies \eqref{eq:zn_prime}.
    
    Iterating \eqref{eq:rel_zn_dn}, we obtain 
    \begin{align}\label{eq:zn_dn}
    	z_n' = \prod_{j=1}^n d_j^{-1}.
    \end{align}
    Let 
    $$
    B_j = \frac{ \gamma_j ( 1 + \gamma_j ) t_j  }{ d_j }.
    $$
    Then,
    \begin{align}
    ( \log d_j )' = \frac{d_j'}{d_j} = \frac{ (1 + \gamma_j) \gamma_j t_j w_j  }{ d_j } = B_j w_j
    \end{align}
    and 
    \begin{align}\label{eq:partial_log_zn_prime}
    \partial_x \log z_n' = - \sum_{j=1}^n ( \log d_j  )' = - \sum_{j=1}^n B_j w_j.
    \end{align}
    Moreover,
    \begin{align*}
    	B_j w_j &= w_j(1 + \gamma_j) \frac{ \gamma_j t_j }{ d_j }
    	= (1 + \gamma_j) w_j \biggl(  1 - \frac{1 + t_j}{d_j} \biggr) \\
    	&= (1 + \gamma_j)( w_j - A_j w_j ) = (1 + \gamma_j) A_j ( w_{j-1} - w_j ).
    \end{align*}
    Thus,
    \begin{align*}
    	| z_n'' / z_n' | = |  \partial_x \log z_n' | \le \sum_{j=1}^n 2 (  w_{j-1}  - w_j  )
    	= 2 (  w_0 - w_n  ) \le \frac{2}{x}.
    \end{align*}
    This proves \eqref{eq:distortion}.
    
    For \eqref{eq:zdot}, let $u_0 = 0$ and 
    $$
    u_j = \frac{\dot{z}_j}{z_j}, \quad j \in \mathbb{N}.
    $$
    Differentiating \eqref{eq:recursive_zj} with respect to $\ve$ gives
    $$
    u_j = u_{j-1} - \frac{\dot{t}_j}{1 + t_j} = u_{j-1} - \frac{t_j \dot{\gamma}_j }{1 + t_j}
    \log 2z_j - \frac{t_j \gamma_j }{1 + t_j} u_j.
    $$
    Collecting the $u_j$ terms, we find that
    \begin{align}\label{eq:uj_fml}
    	u_j = A_j u_{j-1} - (  1 - A_j ) \frac{ \dot{ \gamma }_j }{ \gamma_j } \log ( 2 z_j ).
    \end{align}
    From \eqref{eq:comparison_zn} it follows that for all $x \in (0,1]$ and $j \in \mathbb{N}$, 
    \begin{align}\label{eq:log_zn}
    	| \log(z_j) | \le C | \log(  j + x^{ - \overline{ \beta } }   ) | \le D (  1  + | \log x  |  + \log (  j + 1) ) = D \Lambda_j.
    \end{align}
    Suppose that $|u_{j - 1}| \le C_1 \Lambda_{j-1}$. Combining \eqref{eq:uj_fml}
    and \eqref{eq:log_zn} we obtain 
    \begin{align*}
    	|u_j| \le A_j |u_{j-1}| + (1 - A_j) C \Lambda_j
    	\le A_j C_1 \Lambda_{j-1} + (1 - A_j) D \Lambda_j.
    \end{align*}
    Since $\Lambda_{j-1} \le \Lambda_j$, we obtain 
    \begin{align}\label{eq:uj}
    |u_{j}| \le C_1 \Lambda_{j}
    \end{align}
    when we take $C_1 \ge D$.
    By induction we conclude \eqref{eq:zdot}.
    
    For \eqref{eq:dotprime}, let $M_n = \dot{z}_n' / z_n'$. Differentiating \eqref{eq:zn_dn}
    with respect to $\ve$, we have 
    \begin{align*}
    	M_n = - \sum_{j=1}^n \frac{ \dot{d}_j }{ d_j }.
    \end{align*}
    Moreover,
    \begin{align}\label{eq:dot_tj_dj}
    	\dot{t}_j = 
    	( \dot{\gamma}_j \log( 2 z_j )  + \gamma_j u_j  ) t_j, \quad 
    	\frac{ \dot{t}_j }{  t_j }  = \dot{\gamma}_j \log (  2 z_j ) + \gamma_j u_j, \quad 
    	\dot{d}_j = \dot{\gamma}_j t_j + (1 + \gamma_j)  \dot{t}_j ,
    \end{align}
    and 
    \begin{align*}
    	\biggl| 
    	\frac{ \dot{d}_j  }{ d_j  }
    	\biggr| = \biggl|  \frac{  \dot{\gamma}_j t_j + (1 + \gamma_j)  \dot{t}_j }{ 1 + (1 + \gamma_j) t_j }  \biggr|
    	\le C t_j \biggl(  1 + \biggl| \frac{ \dot{t}_j }{  t_j }  \biggr| \biggr).
    \end{align*}
    Recalling \eqref{eq:log_zn} and \eqref{eq:uj}, we have 
    \begin{align*}
    	|M_n| \le  C \sum_{j=1}^n t_j \Lambda_j \le C \Lambda_n \sum_{j=1}^n t_j.
    \end{align*}
    Using $x \le  2 \log ( 1 + x)$ for $x \in [0,1]$ together with \eqref{eq:recursive_zj} and 
    \eqref{eq:log_zn},
    \begin{align*}
    	\sum_{j=1}^n t_j \le 2 \sum_{j=1}^n \log ( 1 + t_j ) = 2 \sum_{j=1}^n ( \log z_{j-1}  - \log z_j  )
    	= 2 ( \log x - \log z_n ) \le C \Lambda_n.
    \end{align*}
    This proves \eqref{eq:dotprime}:
    \begin{align}\label{eq:Mn}
    	|M_n| \le C \Lambda_n^2.
    \end{align}
    
    For \eqref{eq:jacdot}, we first compute
    \begin{align*}
    	\dot{w}_j &= w_j( M_j - u_j ), \\
    	\dot{B}_j &= \frac{ \dot{\gamma}_j d_j - \dot{d}_j \gamma_j }{ d_j^2 } (1 + \gamma_j) t_j
    	+ \frac{\gamma_j}{d_j} \biggl( 
    	\dot{\gamma}_j t_j + (1 + \gamma_j) \dot{t}_j
    	\biggr),
    	\\
    	\frac{\dot{B}_j}{B_j} &= \frac{ \dot{\gamma}_j }{ \gamma_j } + \frac{ \dot{\gamma}_j }{ 1 + \gamma_j }
    	+ \frac{ \dot{t}_j }{t_j} - \frac{ \dot{d}_j }{d_j}.
    \end{align*}
    Thus, using  \eqref{eq:dot_tj_dj}, 
    \eqref{eq:log_zn} and \eqref{eq:uj}, we find that
    \begin{align*}
    	\biggl|  \frac{\dot{B}_j}{B_j}  \biggr| &\le C \Lambda_j.
    \end{align*}
    Recalling
    \eqref{eq:partial_log_zn_prime}, we have
    \begin{align*}
    	\partial_x \biggl(  \frac{ \dot{z}_n' }{z_n'}  \biggr) = \partial_\ve \partial_x \log z_n' 
    	= - \sum_{j=1}^n \biggl(  \dot{B}_j w_j + B_j \dot{w}_j   \biggr)
    	= - \sum_{j=1}^n B_j w_j \biggl(  
    	\frac{ \dot{B}_j }{B_j} + M_j - u_j
    	\biggr).
    \end{align*}
    Consequently, \eqref{eq:Mn}, \eqref{eq:uj}, \eqref{eq:partial_log_zn_prime}, and 
    \eqref{eq:distortion} yield
    \begin{align*}
    	\biggl| 
    	\partial_x \biggl(  \frac{ \dot{z}_n' }{z_n'}  \biggr) 
    	\biggr| \le  C  \Lambda_n^2  \sum_{j=1}^n B_j w_j = -C \Lambda_n^2 \partial_x \log z_n'
    	\le C x^{-1}  \Lambda^2_n.
    \end{align*}
    This completes the proof of \eqref{eq:jacdot}.
    
    The inequality \eqref{eq:distortion} implies that $z_n'(y) / z_n'( \tilde{y} ) \le C$ for 
    every $y,\tilde{y} \in [1/2,1]$. Consequently, for $y \in [1/2,1]$ we 
    obtain \eqref{eq:Yjac} by applying \eqref{eq:comparison_zn}:
    \begin{align*}
    	z_n'(y) \le C \int_{1/2}^1 z_n'(t) \, dt \le C z_n(1) \le C(n+1)^{ -1 / \overline{\beta} }.
    \end{align*}
    
    To prove \eqref{eq:sumjac}, let 
    $$
    P_j = z_j' z_j^{ - \overline{\beta} }.
    $$
    Using \eqref{eq:recursive_zj} we see that 
    $$
    \frac{P_{j-1}}{P_j} = \frac{ d_j }{ (1 + t_j)^{  \overline{\beta}  } }.
    $$
    Moreover, using the inequality $( 1 + t )^{ \overline{ \beta } } \le 1 + \overline{\beta}t$
    for $t \ge 0$ together with \eqref{eq:recursive_zj} and \eqref{eq:rel_zn_dn}, we obtain
    \begin{align*}
    	P_{j-1} - P_j  = P_j( d_j ( 1 + t_j )^{  - \overline{\beta}  } - 1   ) 
    	\ge P_j \biggl(  \frac{d_j}{ 1 + \overline{\beta} t_j } - 1  \biggr) 
    	\ge C P_j t_j \ge C  z_j'
    \end{align*}
    for a positive constant $C$. Therefore,
    \begin{align*}
    	\sum_{n=0}^\infty z_n'(x) \le 1 +  C \lim_{n\to\infty}  \sum_{j=1}^n ( P_{j-1} - P_j )
    	\le C ( 1 + P_0 ) \le C x^{ - \overline{\beta} }.
    \end{align*}
    
    It remains to verify \eqref{eq:weightedjac}. Let 
    $$
    e_n = \min \{  \frac12,  D (n + 1)^{ - 1 / \overline{\beta} }  \}
    $$
    for a sufficiently large constant $D > 0$ such that
    $$
    z_n(x) \le e_n
    $$
    holds for all $x \in (0, 1/2)$ and $n \in \mathbb{N}$. Since 
    $$
    \lim_{x \to 0+} z_n(x) \log^2 x = 0,
    $$
    integration by parts gives
    \begin{align*}
    	\int_0^{1/2} z_n'(x) \log^2 x \, dx = z_n( 1/2 ) \log^2 (1/2) +  2 \int_0^{1/2}  z_n(x) \frac{ \log(1/x)  }{ x } 
    	\, dx.
    \end{align*}
    We split the remaining integral into two parts and estimate each part separately:
    \begin{align*}
    	&\int_0^{e_n} z_n(x) \frac{ \log(1/x)  }{ x } \, dx \le \int_0^{e_n}  - \log(x) \, dx
    	= e_n - e_n \log e_n
    	\le C (n + 1)^{ - 1 / \overline{\beta} } ( 1 + \log ( n + 1)  ), \\
    	&\int_{e_n}^{1/2} z_n(x) \frac{ \log(1/x)  }{ x } \, dx 
    	\le e_n \int_{e_n}^{1/2}  \frac{ \log(1/x)  }{ x } \, dx 
    	\le e_n \frac{ \log^2 e_n }{ 2 }
    	\le C (n + 1)^{ - 1 / \overline{\beta} } ( 1 + \log ( n + 1)  )^2.
    \end{align*}
    Combined with 
    $$
    \int_0^{1/2} z_n'(x) \, dx \le C (n + 1)^{ - 1 / \overline{\beta} },
    $$
    this yields \eqref{eq:weightedjac}.

\end{proof}

Combining \eqref{eq:zn_prime} and \eqref{eq:distortion} with
\cite[Theorem~3.8]{KL21}, we obtain the following bound,
which will be useful later in the analysis.
For a
special class of functions, it gives a faster rate of memory loss
than \eqref{eq:ml}. 

\begin{lemma}\label{LEM7}
Fix $0 \le s \le \overline{\beta}$. Assume that $f \in L^1(m)$ and that 
the restrictions $f |_{ (0, 1/2) }$ and $f |_{ (1/2, 1) }$ are $C^1$.
Moreover, assume that $\int_0^1 f \, dm = 0$  and that there exists $K > 0$ such that 
for all  $x \in (0,1/2) \cup (1/2, 1)$,
\begin{align*}
	|f(x)| \le K x^{-s}, \quad |f'(x)| \le K x^{ - s - 1 }.
\end{align*}
Then there exists a constant $C > 0$ depending only on $\overline{\beta}, \underline{\beta}, s, K$
such that
\begin{align}\label{eq:ml_fast}
	\Vert \cL_{ \omega }^n   f    \Vert_{ L^1(m) } \le C n^{  s / \overline{\beta} - 1 / \overline{\beta}  },
\end{align} 
whenever $n \in \mathbb{N}$, $\omega \in \Omega$.
\end{lemma}

\begin{proof}
Let $M = 2K$.
We decompose $f(x) = \varphi(x) - \psi(x)$ where 
\begin{align*}
	\varphi(x) = f(x) + M x^{  - s  }, \quad \psi(x) = M x^{-s}.
\end{align*}
Let 
$$
\tilde\varphi = \frac{ \varphi }{ \int_0^1 \varphi \, d m},
\quad 
\tilde\psi = \frac{\psi}{\int_0^1 \psi \, dm}.
$$
We write $\mu$ and $\nu$ respectively for the probability measures with densities $\tilde\varphi $ and $\tilde\psi$.

Note that $\tilde\psi \in \cC_*$. Therefore, $\nu$ is regular in the sense of 
\cite[Definition 3.5]{KL21}; see \cite[Proposition 3.14]{KL21}. 
Below we will verify that 
also $\mu$ is regular in this sense.

Let
$$
\tau_{\omega}(x) = \inf \{ k \ge 1 \: : \:  T_{ \omega }^k(x) \in [  1/2, 1 ] \}.
$$
We denote by $\mathcal{P}_\omega$ the canonical partition (mod $m$) of $[0,1]$ into open subintervals
such that $\tau_\omega$ is constant on each $a \in \mathcal{P}_\omega$. That is, $\mathcal{P}_\omega$ consists 
of intervals 
$$
(x_{\omega, n+1}(1),  x_{\omega, n}(1) ) \quad \text{and} \quad 
(y_{\omega, n+1}(1),  y_{\omega, n}(1) ), \quad n \ge 1,
$$
where $x_{\omega, 0}(t)=t$,
\begin{align*}
	x_{\omega,n}(t) =
	( g_\omega \circ \ldots \circ g_{ \sigma^{n-1} \omega } )(t)
	=  z_{ \sigma^n \omega,  n, 0 }(t)   , \quad y_{\omega, n}(t) = 
	\frac{ x_{ \sigma \omega, n-1}( t ) + 1 }{2}, \quad n \ge 1.
\end{align*}

For $I = (x_{\omega, n+1}(1),  x_{\omega, n}(1) )$, the pushforward $( T_\omega^n )_*( \mu |_I  )$ has density
\begin{align*}
	\rho(t) = \tilde\varphi(  x_{ \omega, n } (  t )  )   x_{ \omega, n } '(  t ), \quad 
	t \in (1/2,1).
\end{align*}
Therefore, using the properties of $f$, we obtain
\begin{align*}
	\biggl| \frac{d}{dt}  \log \rho(t) \biggr|
	&\le \biggl| \frac{  \tilde\varphi' (  x_{ \omega, n } (  t )  )   x_{ \omega, n }' (  t )  }{ \tilde\varphi(  x_{ \omega, n } (  t ))  } \biggr|
	+ \biggl| 
	\frac{ x_{ \omega, n }'' (  t )  }{ x_{ \omega, n }'(  t )   }
	\biggr| \\
	&\le M x_{ \omega, n } (  t )  ^s |  \varphi' (  x_{ \omega, n } (  t )  )   x_{ \omega, n }' (  t ) | + \biggl| 
	\frac{ x_{ \omega, n }'' (  t )   }{ x_{ \omega, n }'(  t )    }
	\biggr| \\
	&\le C \biggl| \frac{ x_{ \omega, n }'(t) }{ x_{ \omega, n }(t) } \biggr|
	+ \biggl| 
	\frac{ x_{ \omega, n }'' (  t )    }{ x_{ \omega, n }'(  t )   }
	\biggr|,
\end{align*}
where $C$ depends only on $K,s$. It follows by 
\eqref{eq:zn_prime} and \eqref{eq:distortion} that, for any 
$t \in (1/2,1)$, 
\begin{align}\label{eq:reg_rho}
	\biggl| \frac{d}{dt}  \log \rho(t) \biggr| \le C, 
\end{align}
where $C$ depends only on $K,s, \underline{\beta}, \overline{\beta}$.
By a similar computation we obtain \eqref{eq:reg_rho}
in the case $I = (y_{\omega, n+1}(1),  y_{\omega, n}(1) )$.
In the terminology of \cite[Definition 3.5]{KL21} this means that
$\mu$ is a regular measure.

Moreover, using the properties of $f$ and \eqref{eq:comparison_zn} we have
\begin{align*}
	\mu( \tau_\omega \ge n ) \le C \int_0^{ x_{ \omega, n }(1) } x^{-s} \, dx
	\le C x_{\omega,n}(1)^{ 1 - s } \le C n^{  s / \overline{\beta} - 1 / \overline{\beta}  }.
\end{align*}
Similarly $	\nu( \tau_\omega \ge n ) \le C n^{  s / \overline{\beta} - 1 / \overline{\beta}  }$. The upper bound \eqref{eq:ml_fast} now follows 
from \cite[Theorem~3.8]{KL21}.
\end{proof}

\subsection{Identities for random transfer operators}
For $n\in \mathbb N_0$, $|\varepsilon|\le \varepsilon_0$ and a measurable map $u\colon \Omega \times [\frac  1 2, 1]\to \mathbb R$ such that $u_\omega:=u(\omega, \cdot)\in C^1$, $\omega \in \Omega$ we define $K_{n, \varepsilon}u\colon \Omega \times (0, 1] \to \mathbb R$ by 
\begin{equation}\label{K}
(K_{n, \varepsilon}u)_\omega (x):=\frac 1 2 z_{\omega, n, \varepsilon}'(x)u_{\sigma^{-(n+1)}\omega}\left (\frac{1+z_{\omega, n, \varepsilon}(x)}{2}\right ), \quad (\omega, x)\in \Omega \times (0, 1].
\end{equation}
Observe that 
\begin{equation}\label{K0}
(K_{0, \varepsilon}u)_\omega (x)=\frac 1 2 u_{\sigma^{-1}\omega}\left (\frac{1+x}{2}\right ), \quad (\omega, x)\in \Omega \times (0, 1].
\end{equation}

Next, for $|\varepsilon|\le \varepsilon_0$ and a measurable $u\colon \Omega \times [\frac 1 2, 1]\to \mathbb R$ such that $u_\omega \in C^1$ for $\omega \in \Omega$ and $C_u:=\sup_{\omega \in \Omega}\|u_\omega\|_{C^1}<\infty$, we define $\mathcal E_\varepsilon u\colon \Omega \times (0, 1]\to \mathbb R $ and $\mathcal R_\varepsilon u \colon \Omega \times [\frac 1 2, 1]\to \mathbb R$ by
\begin{equation}\label{mathE}
(\mathcal E_\varepsilon u)_\omega(x):=\begin{cases}
\sum_{n\ge 0}(K_{n, \varepsilon}u)_\omega (x) & x\in (0, \frac 1 2); \\
u_\omega (x) & x\in [\frac 1 2, 1],
\end{cases} \quad \omega \in \Omega, 
\end{equation}
and 
\begin{equation}\label{mathR}
(\mathcal R_\varepsilon u)_\omega (x):=\sum_{n\ge 0}(K_{n, \varepsilon}u)_\omega (x), \quad (\omega, x)\in \Omega \times [\frac 1 2, 1].
\end{equation}
Since $(1+z_{\omega,n,\varepsilon}(x))/2\in [\frac 1 2, 1]$, it follows
from~\eqref{K} that
\[
    |(K_{n,\varepsilon}u)_\omega(x)|
    \leq \frac{C_u}{2}
    z_{\omega,n,\varepsilon}'(x), \quad \text{for $\omega \in \Omega$ and $x\in (0, 1]$.}
\]
Consequently, by~\eqref{eq:sumjac} in Lemma~\ref{lem:zn_estimates},
\[
\begin{aligned}
    \sum_{n\geq 0}|(K_{n,\varepsilon}u)_\omega(x)|
    &\leq \frac{C_u}{2}
    \sum_{n\geq 0}z_{\omega,n,\varepsilon}'(x)
    \leq \frac{C_u}{2}x^{-\overline{\beta}}
    <\infty
\end{aligned}
\]
for every $x\in (0, 1]$ and $\omega\in\Omega$.
This establishes the absolute pointwise convergence of
the series appearing in~\eqref{mathE} and~\eqref{mathR}.

Furthermore, since $\Lambda_n(x)\geq 1$, it follows
from~\eqref{eq:weightedjac} in Lemma~\ref{lem:zn_estimates} that
\[
\begin{aligned}
    \|(K_{n,\varepsilon}u)_\omega\|_{L^1(0, \frac 1 2)}
    &\leq \frac{C_u}{2}
    \int_0^{\frac 1 2} z_{\omega,n,\varepsilon}'(x)\,dx\\
    &\leq \frac{C_u}{2}
    \int_0^{\frac 1 2} z_{\omega,n,\varepsilon}'(x)
    \Lambda_n(x)^2\,dx\\
    &\leq D
    (n+1)^{-1/\overline{\beta}}(1+\log(n+1))^2,
\end{aligned}
\]
for $\omega \in \Omega$ and $n\in \mathbb N$, where $D>0$ is independent of these.
Since $\overline{\beta}<1$, we have
\[
    \sum_{n\geq 0}
    (n+1)^{-1/\overline{\beta}}(1+\log(n+1))^2<\infty,
\]
and consequently $\sup_{\omega \in \Omega}\|(\mathcal E_\varepsilon u)_\omega\|_{L^1(0, 1]}<\infty$. Similarly, using~\eqref{eq:Yjac} we obtain that  $\sup_{\omega \in \Omega}\|(\mathcal R_\varepsilon u)_\omega\|_{L^1[\frac 1 2, 1]}<\infty$.

\begin{remark}
The operator $\mathcal R_\ve$ is the random analogue of the transfer
operator $P_\alpha$ for the induced map in the stationary setting
of \cite[Sections 2 and 3]{K16}. Indeed, let $S_\ve : \Omega \times [0,1] \to \Omega \times [0,1]$ be the skew product map 
$$
S_\ve(\omega, x) =  (  \sigma(\omega), T_{\omega, \ve}(x)  ).
$$
Let $Y = [1/2,1]$. The first-return map to $\Omega\times Y$ is given by
$$
\hat{S}_\ve(\omega, y) = S_\ve^{  \tau_{ \ve }(\omega, y)  }(\omega, y),
\quad 
\tau_{\ve }(\omega, y) = \inf \{  n \ge 1 \: : \:  S_\ve^n(\omega, y) \in \Omega \times Y  \}.
$$
Let $\tilde{m} = 2 m |_Y$. Then, if $\mu$ is a probability measure on $\Omega \times Y$
with a density
$u$ with respect to $\bP \times \tilde{m}$ as in the definition of $\mathcal{R}_\ve$,
a straightforward computation shows that $\mathcal{R}_\ve u$ is the density of the 
pushforward measure $( \hat{S}_\ve )_* \mu$.
\end{remark}

\begin{lemma}\label{L8}
Let $u\colon \Omega \times [\frac 1 2, 1]\to \mathbb R$ be a measurable map such that $u_\omega \in C^1$ for $\omega \in \Omega$ and $\sup_{\omega \in \Omega}\|u_\omega\|_{C^1}<\infty$. Then for $\omega \in \Omega$ and $|\varepsilon|\le \varepsilon_0$,
\[
(\mathcal E_\varepsilon u)_\omega-\mathcal L_{\sigma^{-1}\omega, \varepsilon}(\mathcal E_\varepsilon u)_{\sigma^{-1}\omega}=\begin{cases}
u_\omega-(\mathcal R_\varepsilon u)_\omega & \text{on $[\frac 1 2, 1)$};\\
0 & \text{on $(0, \frac 1 2 )$.}
\end{cases}
\]
\end{lemma}

\begin{proof}
We have
\begin{align*}
 \mathcal L_{\sigma^{-1}\omega, \varepsilon}(\mathcal E_\varepsilon u)_{\sigma^{-1}\omega}(x)
    = g_{\sigma^{-1}\omega,\varepsilon}'(x)
    (\mathcal E_\varepsilon u)_{\sigma^{-1}\omega}(g_{\sigma^{-1}\omega,\varepsilon}(x))
    +\frac12(\mathcal E_\varepsilon u)_{\sigma^{-1}\omega}((1+x)/2).
\end{align*}
Since $r(x):=(1+x)/2\in [\frac 1 2, 1]$ for every $x\in[0,1]$,
it follows from~\eqref{mathE} that
\begin{align*}
    \frac12(\mathcal E_\varepsilon u)_{\sigma^{-1}\omega}(r(x))
    =\frac12 u_{\sigma^{-1}\omega}(r(x))
    =(K_{0,\varepsilon}u)_\omega(x),
\end{align*}
where the second equality follows from~\eqref{K0}.

On the other hand, for every $x\in(0,1)$, we have
$g_{\sigma^{-1}\omega,\varepsilon}(x)\in (0, \frac 1 2)$. Hence, by~\eqref{mathE},
\[
    (\mathcal E_\varepsilon u)_{\sigma^{-1}\omega}(g_{\sigma^{-1}\omega,\varepsilon}(x))
    =\sum_{n\geq 0}
    (K_{n,\varepsilon}u)_{\sigma^{-1}\omega}(g_{\sigma^{-1}\omega,\varepsilon}(x)).
\]
We claim that
\begin{equation}\label{eq:shift-K}
    g_{\sigma^{-1}\omega,\varepsilon}'(x)
    (K_{n,\varepsilon}u)_{\sigma^{-1}\omega}(g_{\sigma^{-1}\omega,\varepsilon}(x))
    =(K_{n+1,\varepsilon}u)_\omega(x)
\end{equation}
for every $n\geq 0$.
Indeed, since \begin{equation}\label{zwn}z_{\omega', n, \varepsilon}(x)=g_{\sigma^{-n}\omega', \varepsilon}(z_{\omega', n-1, \varepsilon}(x))\end{equation} for $n\ge 1$ and $z_{\omega', 0, \varepsilon}(x)=x$, iterating
 we obtain
\begin{align*}
    z_{\sigma^{-1}\omega,n,\varepsilon}\circ g_{\sigma^{-1}\omega,\varepsilon}
    &=
    g_{\sigma^{-(n+1)}\omega,\varepsilon}
    \circ\ldots\circ
    g_{\sigma^{-2}\omega,\varepsilon}
    \circ g_{\sigma^{-1}\omega,\varepsilon}\\
    &=z_{\omega,n+1,\varepsilon}.
\end{align*}
Differentiating with respect to $x$, we obtain
\[
    z_{\sigma^{-1}\omega ,n,\varepsilon}'(g_{\sigma^{-1}\omega,\varepsilon}(x))
    g_{\sigma^{-1}\omega,\varepsilon}'(x)
    =z_{\omega,n+1,\varepsilon}'(x).
\]
Consequently, by~\eqref{K},
\begin{align*}
    &g_{\sigma^{-1}\omega,\varepsilon}'(x)
    (K_{n,\varepsilon}u)_{\sigma^{-1}\omega}(g_{\sigma^{-1}\omega,\varepsilon}(x))\\
    &\quad=
    \frac12 g_{\sigma^{-1}\omega,\varepsilon}'(x)
z_{\sigma^{-1}\omega,n,\varepsilon}'(g_{\sigma^{-1}\omega,\varepsilon}(x))
    u_{\sigma^{-(n+2)}\omega}
    \left(
        \frac{1+
        z_{\sigma^{-1}\omega,n,\varepsilon}(g_{\sigma^{-1}\omega,\varepsilon}(x))}
        {2}
    \right)\\
    &\quad=
    \frac12 z_{\omega,n+1,\varepsilon}'(x)
    u_{\sigma^{-(n+2)}\omega}
    \left(
        \frac{1+z_{\omega,n+1,\varepsilon}(x)}{2}
    \right)\\
    &\quad=(K_{n+1,\varepsilon}u)_\omega(x).
\end{align*}
This establishes \eqref{eq:shift-K}.

We now have 
\begin{align*}
    g_{\sigma^{-1}\omega,\varepsilon}'(x)
    (\mathcal E_\varepsilon u)_{\sigma^{-1}\omega}(g_{\sigma^{-1}\omega,\varepsilon}(x))
    &\quad=
    \sum_{n\geq 0}g_{\sigma^{-1}\omega,\varepsilon}'(x)
    (K_{n,\varepsilon}u)_{\sigma^{-1}\omega}(g_{\sigma^{-1}\omega,\varepsilon}(x))\\
    &\quad=
    \sum_{n\geq 0}(K_{n+1,\varepsilon}u)_\omega(x)\\
    &\quad=
    \sum_{n\geq 1}(K_{n,\varepsilon}u)_\omega(x).
\end{align*}
Combining the above identities, we conclude that
\begin{align*}
\mathcal L_{\sigma^{-1}\omega, \varepsilon}(\mathcal E_\varepsilon u)_{\sigma^{-1}\omega}(x)    =
    \sum_{n\geq 1}(K_{n,\varepsilon}u)_\omega(x)
    +(K_{0,\varepsilon}u)_\omega(x)
    =
    \sum_{n\geq 0}(K_{n,\varepsilon}u)_\omega(x),
\end{align*}
for every $x\in(0,1)$ and  $\omega\in\Omega$.

In particular, for $x\in (0, \frac 1 2)$, it follows from~\eqref{mathE} that
\[
\mathcal L_{\sigma^{-1}\omega, \varepsilon}(\mathcal E_\varepsilon u)_{\sigma^{-1}\omega}(x)    =(\mathcal E_\varepsilon u)_\omega(x).
\]
On the other hand, for $x\in [\frac 1 2, 1)$,
it follows from~\eqref{mathR} that
\[
\mathcal L_{\sigma^{-1}\omega, \varepsilon}(\mathcal E_\varepsilon u)_{\sigma^{-1}\omega}(x)    =(\mathcal R_\varepsilon u)_\omega(x).
\]
Since $(\mathcal E_\varepsilon u)_\omega(x)=u_\omega(x)$
for $x\in [\frac 1 2, 1]$, we conclude that the statement of the lemma holds.

\end{proof}

\begin{lemma}
For $|\varepsilon|\le \varepsilon_0$, set
\begin{equation}\label{ueps}
u^\varepsilon (\omega, \cdot):=h_{\omega, \varepsilon}\rvert_{[\frac 1 2, 1]}, \quad \omega \in \Omega,
\end{equation}
and 
\begin{equation}\label{heps}
h^\varepsilon (\omega, \cdot):=h_{\omega, \varepsilon}, \quad \omega \in \Omega.
\end{equation}
Then 
\begin{equation}\label{twoeq}
h^\varepsilon=\mathcal E_\varepsilon u^\varepsilon \quad \text{and} \quad u^\varepsilon=\mathcal R_\varepsilon u^\varepsilon.
\end{equation}

\end{lemma}

\begin{proof}
By Remark~\ref{rem1}, $\sup_{\omega \in \Omega}\|u^\varepsilon (\omega, \cdot)\|_{C^1[\frac 1 2, 1]}<\infty$ whenever $|\varepsilon|\le \varepsilon_0$. Next, 
we have 
\[
    h_{\omega,\varepsilon}
    =
    \mathcal L_{\sigma^{-1}\omega,\varepsilon}
    h_{\sigma^{-1}\omega,\varepsilon},
\]
and thus
\begin{equation}\label{baseinduct}
\begin{split}
    h_{\omega,\varepsilon}(x)
    &=
    g_{\sigma^{-1}\omega, \varepsilon}'(x)h_{\sigma^{-1}\omega, \varepsilon}(g_{\sigma^{-1}\omega, \varepsilon}(x))
    +\frac12 h_{\sigma^{-1}\omega, \varepsilon}(r(x))\\
    &=
    z_{\omega, 1, \varepsilon}'(x)h_{\sigma^{-1}\omega, \varepsilon}(z_{\omega, 1, \varepsilon}(x))
    +\frac12 u^\varepsilon_{\sigma^{-1}\omega}(r(x))\\
    &=
    z_{\omega, 1, \varepsilon}'(x)h_{\sigma^{-1}\omega, \varepsilon}(z_{\omega, 1, \varepsilon}(x))
    +(K_{0,\varepsilon}u^\varepsilon)_\omega(x),
    \end{split}
\end{equation}
where $r(x)=(1+x)/2$ as in the proof of Lemma~\ref{L8}.

We now claim that, for every integer $N\geq 1$,
\begin{equation}\label{expansion}
    h_{\omega,\varepsilon}(x)
    =
    \sum_{n=0}^{N-1}
    (K_{n,\varepsilon}u^\varepsilon)_\omega(x)
    +Q_{\omega,N,\varepsilon}(x),
\end{equation}
where
\begin{equation}\label{remQ}
    Q_{\omega,N,\varepsilon}(x)
    :=
    z_{\omega, N, \varepsilon}'(x)h_{\sigma^{-N}\omega, \varepsilon}(z_{\omega, N, \varepsilon}(x)).
\end{equation}
We establish \eqref{expansion}
by induction on $N$. For $N=1$, \eqref{expansion} follows from~\eqref{baseinduct}.
Suppose now that
\eqref{expansion} holds for
some $N\geq 1$. Then
\[
    h_{\sigma^{-N}\omega, \varepsilon}(t)
    =
    g_{\sigma^{-(N+1)}\omega,  \varepsilon}'(t)h_{\sigma^{-(N+1)}\omega, \varepsilon}(g_{\sigma^{-(N+1)}\omega, \varepsilon}(t))
    +\frac12 h_{\sigma^{-(N+1)}\omega, \ve}(r(t)), 
\]
as $h_{\sigma^{-N}\omega, \varepsilon}=\mathcal L_{\sigma^{-(N+1)}\omega, \varepsilon}h_{\sigma^{-(N+1)}\omega, \varepsilon}$.
Taking $t=z_{\omega, N, \varepsilon}(x)$, we obtain
\begin{equation}\label{2050}
\begin{split}
 h_{\sigma^{-N}\omega, \varepsilon}(z_{\omega, N, \varepsilon}(x))
    &=
    g_{\sigma^{-(N+1)}\omega,  \varepsilon}'(z_{\omega, N, \varepsilon}(x))h_{\sigma^{-(N+1)}\omega, \varepsilon}(g_{\sigma^{-(N+1)}\omega,  \varepsilon}(z_{\omega, N, \varepsilon}(x)))\\
    &\phantom{=}
    +\frac12 h_{\sigma^{-(N+1)}\omega, \ve}(r(z_{\omega, N, \varepsilon}(x))).
    \end{split}
\end{equation}
By~\eqref{zwn},
\[
    z_{\omega, N+1, \varepsilon}=g_{\sigma^{-(N+1)}\omega, \varepsilon}\circ z_{\omega, N, \varepsilon},
\]
and thus\[
    g_{\sigma^{-(N+1)}\omega, \varepsilon}(z_{\omega, N, \varepsilon}(x))=z_{\omega, N+1, \varepsilon}(x).
\]
Next, the chain rule implies that \[
     g_{\sigma^{-(N+1)}\omega, \varepsilon}'(z_{\omega, N, \varepsilon}(x)) z_{\omega, N, \varepsilon}'(x)=z_{\omega, N+1, \varepsilon}'(x).
\]
Multiplying~\eqref{2050}
by $z_{\omega, N, \varepsilon}'(x)$ and using
\eqref{remQ}, we obtain
\begin{align*}
    Q_{\omega,N,\varepsilon}(x)
    &=
    z_{\omega, N+1, \varepsilon}'(x)
    h_{\sigma^{-(N+1)}\omega, \varepsilon}(z_{\omega, N+1, \varepsilon}(x))\\
    &\quad+
    \frac12 z_{\omega, N, \varepsilon}'(x)
    h_{\sigma^{-(N+1)}\omega, \varepsilon}(r(z_{\omega, N, \varepsilon}(x))) \\
   &= Q_{\omega, N+1, \varepsilon}(x)\\
    &\quad+
    \frac12 z_{\omega, N, \varepsilon}'(x)
    u_{\sigma^{-(N+1)}\omega}^\varepsilon(r(z_{\omega, N, \varepsilon}(x))) \\
    &=Q_{\omega, N+1, \varepsilon}(x)+(K_{N, \varepsilon}u^\varepsilon)_\omega(x).
\end{align*}

Consequently, 
\begin{align*}
    h_{\omega,\varepsilon}(x)
    &=
    \sum_{n=0}^{N-1}
    (K_{n,\varepsilon}u^\varepsilon)_\omega(x)
    +Q_{\omega,N,\varepsilon}(x)\\
    &=
    \sum_{n=0}^{N-1}
    (K_{n,\varepsilon}u^\varepsilon)_\omega(x)
    +(K_{N,\varepsilon}u^\varepsilon)_\omega(x)
    +Q_{\omega,N+1,\varepsilon}(x)\\
    &=
    \sum_{n=0}^{N}
    (K_{n,\varepsilon}u^\varepsilon)_\omega(x)
    +Q_{\omega,N+1,\varepsilon}(x).
\end{align*}
yielding~\eqref{expansion} for $N+1$. This completes the proof of~\eqref{expansion}.

We next establish that
\begin{equation}\label{remQ2}
    \sup_{\omega\in\Omega}
    \|Q_{\omega,N,\varepsilon}\|_{L^1[0,1]}
    \longrightarrow 0
\end{equation}
as $N\to\infty$, uniformly with respect to
$\varepsilon$. Since $Q_{\omega, N,\varepsilon}\ge 0 $,
\[
    \|Q_{\omega,N,\varepsilon}\|_{L^1[0,1]}
    =
    \int_0^1 z_{\omega, N, \varepsilon}'(x)h_{\sigma^{-N}\omega, \varepsilon}(z_{\omega, N, \varepsilon}(x))\,dx.
\]
Recall that $z_{\omega, N, \varepsilon}$ is strictly increasing,
$z_{\omega, N, \varepsilon}(0)=0$, and $z_{\omega, N, \varepsilon}'(x)>0$ for $x\in(0,1]$.
For every $\xi\in(0,1)$, performing the change
of variables $t=z_{\omega, N, \varepsilon}(x)$, we obtain
\[
    \int_\xi^1 z_{\omega, N, \varepsilon}'(x)h_{\sigma^{-N}\omega, \varepsilon}(z_{\omega, N, \varepsilon}(x))\,dx
    =
    \int_{z_{\omega, N, \varepsilon}(\xi)}^{z_{\omega, N, \varepsilon}(1)}h_{\sigma^{-N}\omega, \varepsilon}(t)\,dt.
\]
Since $z_{\omega, N, \varepsilon}(\xi)\to 0$ as $\xi\to 0^+$,
the monotone convergence theorem gives
\begin{align*}
    \|Q_{\omega,N,\varepsilon}\|_{L^1[0,1]}
    &=
    \int_0^{z_{\omega,N,\varepsilon}(1)}
    h_{\sigma^{-N}\omega,\varepsilon}(t)\,dt.
\end{align*}
By~\eqref{eq:ss-density-bound}, we have
\[
    h_{\sigma^{-N}\omega,\varepsilon}(t)
    \leq at^{-\overline{\beta}},
    \qquad t\in(0,1].
\]
Since $\overline{\beta}<1$, it follows that
\begin{align*}
    \|Q_{\omega,N,\varepsilon}\|_{L^1[0,1]}
    &\leq
    a\int_0^{z_{\omega,N,\varepsilon}(1)}
    t^{-\overline{\beta}}\,dt\\
    &=
    \frac{a}{1-\overline{\beta}}
    \bigl(z_{\omega,N,\varepsilon}(1)\bigr)^{1-\overline{\beta}}.
\end{align*}
On the other hand, applying~\eqref{eq:comparison_zn}
with $x=1$, we obtain
\[
    z_{\omega,N,\varepsilon}(1)
    \leq C(N+1)^{-1/\overline{\beta}}.
\]
Combining the preceding two estimates, we conclude
that
\[
    \|Q_{\omega,N,\varepsilon}\|_{L^1[0,1]}
    \leq C(N+1)^{-(1-\overline{\beta})/\overline{\beta}},
\]
yielding~\eqref{remQ2}. It follows from~\eqref{expansion} and~\eqref{remQ2} that 
\[
    h_{\omega, \varepsilon}=\sum_{n=0}^{\infty}
    (K_{n,\varepsilon}u^\varepsilon)_\omega \quad \text{in $L^1(m)$.}
\]
This implies that $h^\varepsilon (\omega, \cdot)$ and $(\mathcal E_\varepsilon u^\varepsilon)_\omega$ coincide on $(0, \frac 1 2)$.  On the other hand, by the definition of $\mathcal E_\varepsilon$ and $u^\varepsilon$, they trivially coincide on $[\frac 1 2, 1]$. This proves the first equality in~\eqref{twoeq}. The second one now follows by applying Lemma~\ref{L8}.
\end{proof}

Before proceeding, we note that 
\begin{equation}\label{eq:Kdot}
(\dot K_{n, \varepsilon}u)_\omega(x)
=\tfrac12z_{\omega, n, \varepsilon}'(x)\left[
 M_{\omega, n, \varepsilon}(x)u_{\sigma^{-(n+1)}\omega}(y_{\omega, n, \varepsilon}(x))
+\tfrac12\dot z_{\omega, n, \varepsilon}(x)u'_{\sigma^{-(n+1)}\omega}(y_{\omega, n, \varepsilon}(x))
\right],
\end{equation}
where $M_{\omega, n, \varepsilon}=\frac{\dot z_{\omega, n, \varepsilon}'(x)}{z_{\omega, n, \varepsilon}'(x)}$ and $y_{\omega, n, \varepsilon}(x)=(1+z_{\omega, n, \varepsilon}(x))/2$. For $n=0$, this derivative vanishes as $(K_{0, \varepsilon}u)_\omega (x)$ does not depend on $\varepsilon$.

For $j\in \{0, 1, 2\}$, let $\mathcal Y_j$ denote the Banach space of all measurable maps $u\colon \Omega \times [\frac 1 2, 1]\to \mathbb R$ such that $u_\omega \in C^j$ for  $\omega \in \Omega$ and 
\[
\|u\|_{\mathcal Y_j}:=\sup_{\omega \in \Omega}\|u_\omega \|_{C^j}<\infty.
\]
For a measurable set $B \subset [0,1]$, let $L^\infty( \Omega; L^1(B) )$ denote the 
Banach space
of all measurable maps $f : \Omega \times B \to \mathbb{R}$, for which 
$$
\Vert f \Vert_{ L^\infty( \Omega; L^1(B) ) } := \sup_{\omega \in \Omega}
\int_B |f(\omega, x)| \, dm(x) < \infty.
$$

\begin{lemma}\label{lem:operators}
Let $a_n=(n+1)^{-1/{\overline{\beta}}}(1+\log(n+1))^2$.
There is a constant $C>0$ such that:
\begin{equation}\label{1430}
\begin{split}
\sup_{\omega \in \Omega}\|(\dot K_{n,\varepsilon}u)_\omega\|_{L^1(0, \frac 1 2)}
&\le Ca_n\|u\|_{\mathcal Y_1}, \quad u\in \mathcal Y_1\\
\|\dot K_{n,\varepsilon}u\|_{\mathcal Y_1}
&\le Ca_n\|u\|_{\mathcal Y_2}, \quad u\in \mathcal Y_2.
\end{split}
\end{equation}
Moreover, 
\[
\dot{\mathcal{E}}_\varepsilon \colon \mathcal Y_1 \longrightarrow L^\infty(\Omega;L^1 (0, 1]) \quad \text{and}
\quad
\dot{\mathcal R}_\varepsilon \colon \mathcal Y_2 \longrightarrow \mathcal Y_1
\]
given by 
\[
(\dot{\mathcal{E}}_\varepsilon u)_\omega:=\dot{(\mathcal E_\varepsilon u)_{\omega}} \quad \text{and} \quad (\dot{\mathcal{R}}_\varepsilon u)_\omega:=\dot{(\mathcal R_\varepsilon u)_{\omega}}, \quad \omega \in \Omega
\]
are bounded linear operators satisfying
\begin{align}\label{eq:unif_op_norms}
\sup_{|\varepsilon|\leq\varepsilon_0}
\left(
\|\dot{\mathcal E}_\varepsilon\|_{\mathcal Y_1\to L^\infty(\Omega;L^1(0,1])}
+
\|\dot{\mathcal R}_\varepsilon\|_{\mathcal Y_2\to\mathcal Y_1}
\right) < \infty.
\end{align}
Finally, for every $u\in \mathcal Y_1$ we have 
\begin{equation}\label{eq:Eweighted}
|(\mathcal E_\varepsilon u)_\omega(x)|\le C\|u\|_{\mathcal Y_1}x^{-\overline{\beta}},
\quad
|(\mathcal E_\varepsilon u)_\omega'(x)|
\le C\|u\|_{\mathcal Y_1}x^{-\overline{\beta}-1}
\end{equation}
on the two separate intervals $(0, \frac 1 2)$ and $[\frac 1 2, 1]$.
\end{lemma}

\begin{proof}
It follows from~\eqref{eq:zdot}, \eqref{eq:dotprime} and~\eqref{eq:Kdot} that 
\[
|(\dot K_{n, \varepsilon}u)_\omega(x)|\le C\|u\|_{\mathcal Y_1}z_{\omega, n, \varepsilon}'(x)\Lambda_n (x)^2
\]
Integrating over $(0, \frac 1 2)$ and using~\eqref{eq:weightedjac} yields the first inequality in~\eqref{1430}. On the other hand, on $[\frac 1 2, 1]$ we have
\[
|(\dot K_{n, \varepsilon}u)_\omega| \le Ca_n\|u\|_{\mathcal Y_1},
\]
where we used~\eqref{eq:Yjac} and the observation that $\Lambda_n(x)\le C(1+\log (n+1))$ on $[\frac 1 2, 1]$. Next, 
\[
\begin{split}
&(\dot K_{n, \varepsilon}u)_\omega'(x)\\
&=\frac{1}{2}z_{\omega, n, \varepsilon}''(x)\left[
 M_{\omega, n, \varepsilon}(x)u_{\sigma^{-(n+1)}\omega}(y_{\omega, n, \varepsilon}(x))
+\tfrac12\dot z_{\omega, n, \varepsilon}(x)u'_{\sigma^{-(n+1)}\omega}(y_{\omega, n, \varepsilon}(x))
\right]\\
&\phantom{=}+\frac 1 2 z_{\omega, n, \varepsilon}'(x)\left[ M_{\omega, n, \varepsilon}'(x)u_{\sigma^{-(n+1)}\omega}(y_{\omega, n, \varepsilon}(x))+\frac 1 2 M_{\omega, n, \varepsilon}(x)z_{\omega, n, \varepsilon}'(x) u_{\sigma^{-(n+1)}\omega}'(y_{\omega, n, \varepsilon}(x))\right ] \\
&\phantom{=}+\frac 1 2 z_{\omega, n, \varepsilon}'(x)\left [\frac 1 2 \dot z_{\omega, n, \varepsilon}'(x)u'_{\sigma^{-(n+1)}\omega}(y_{\omega, n, \varepsilon}(x))+\frac  14  \dot z_{\omega, n, \varepsilon}(x) z_{\omega, n, \varepsilon}'(x)u_{\sigma^{-(n+1)}\omega}''(y_{\omega, n, \varepsilon}(x))\right ].
\end{split}
\]
By using the estimates from Lemma~\ref{lem:zn_estimates} one can easily verify that 
\[
|(\dot K_{n, \varepsilon}u)_\omega'| \le Ca_n \|u\|_{\mathcal Y_2} \quad \text{on $[\frac 1 2, 1]$,}
\]
which yields the second estimate in~\eqref{1430}.

The summability of the sequence $(a_n)_n$ together with~\eqref{1430} yields the second conclusion of the lemma.

In addition, the first estimate in~\eqref{eq:Eweighted} follows from~\eqref {eq:Yjac} readily. Moreover, since 
\[
(K_{n, \varepsilon}u)_\omega' (x)=\frac 1 2 z_{\omega, n, \varepsilon}''(x)u_{\sigma^{-(n+1)}\omega}\left (\frac{1+z_{\omega, n, \varepsilon}(x)}{2}\right )+\frac 1 4(z_{\omega, n, \varepsilon}'(x))^2 u_{\sigma^{-(n+1)}\omega}'\left (\frac{1+z_{\omega, n, \varepsilon}(x)}{2}\right ).
\]
Consequently,
\begin{equation}\label{1718}
\begin{split}
    |(K_{n,\varepsilon}u)'_\omega(x)|
    &\le
    \frac12|z_{\omega, n, \varepsilon}''(x)|\|u\|_{\mathcal Y_1}
    +\frac14(z_{\omega, n, \varepsilon}'(x))^2\|u\|_{\mathcal Y_1}\\
    &\le
    C\|u\|_{\mathcal Y_1}
    \left(
        |z_{\omega, n, \varepsilon}''(x)|+(z_{\omega, n, \varepsilon}'(x))^2 \right ) \\
       & \leq C\|u\|_{\mathcal Y_1}x^{-1}z_{\omega, n, \varepsilon}'(x)
    \end{split}
\end{equation}
where we used~\eqref{eq:zn_prime} and~\eqref{eq:distortion} in the last step. Let $I=[\alpha,\beta]$ be an arbitrary compact
subinterval of $(0, \frac  12 )$.
Combining~\eqref{eq:comparison_zn} and~\eqref{eq:zn_prime}, we obtain,
for every $n\geq 1$ and $x\in I$,
\[
    z_{\omega, n, \varepsilon}'(x)
    \le \frac{z_{\omega, n, \varepsilon}(x)}{x}
    \le
    \frac{C}{x}(x^{-{\overline{\beta}}}+n)^{-1/{\overline{\beta}}}
    \le 
    \frac{C}{\alpha}(n+1)^{-1/{\overline{\beta}}},
\]
where the last inequality follows from
$x^{-{\overline \beta}}\geq 1$ for $x\in(0,1]$.
Hence, \eqref{1718}
gives that 
\begin{align*}
    \sup_{x\in I}
    |(K_{n,\varepsilon}u)_\omega'(x)|
    &\leq
    C\|u\|_{\mathcal Y_1}
    \sup_{x\in I}(x^{-1}z_{\omega, n, \varepsilon}'(x))\\
    &\leq
    \frac{C}{\alpha}\|u\|_{\mathcal Y_1}
    \sup_{x\in I}z_{\omega, n, \varepsilon}'(x)\\
    &\leq
    C_\alpha\|u\|_{\mathcal Y_1}(n+1)^{-1/{\overline{\beta}}}.
\end{align*}
Thus, the series
$
    \sum_{n\geq 0}
    (K_{n,\varepsilon}u)'_\omega
$
converges uniformly on $I$, with bounds uniform
in $\omega$ and $\varepsilon$.
Consequently, the series defining
$(\mathcal E_\varepsilon u)_\omega$ can be differentiated
term by term on $I$. Since $I$ was an arbitrary
compact subinterval of $(0, \frac 1 2)$, we conclude that
$(\mathcal E_\varepsilon u)_\omega\in C^1(0, \frac 1 2)$ and
\[
    (\mathcal E_\varepsilon u)_\omega'(x)
    =
    \sum_{n\geq 0}
    (K_{n,\varepsilon}u)_\omega'(x),
    \qquad x\in (0, \frac 1 2).
\]
Finally, using~\eqref{eq:sumjac}
we obtain
\[
\begin{split}
    |(\mathcal E_\varepsilon u)_\omega'(x)|
    \le 
    \sum_{n\geq 0}
    |(K_{n,\varepsilon}u)_\omega'(x)| \le 
    C\|u\|_{\mathcal Y_1}x^{-1}
    \sum_{n\geq 0}z_{\omega, n, \varepsilon}'(x) &\le 
    C\|u\|_{\mathcal Y_1}x^{-1}x^{-\overline{\beta}} \\
    &\le 
    C\|u\|_{\mathcal Y_1}x^{-\overline{\beta}-1}.
    \end{split}
\]
This establishes the second inequality in~\eqref{eq:Eweighted}
for $x\in (0, \frac 1 2)$.

It remains to consider the case $x\in [\frac 1 2, 1]$.
By the definition of $\mathcal E_\varepsilon$, we have
\[
    |(\mathcal E_\varepsilon u)_\omega'(x)|
    =|u_\omega'(x)|
    \leq \|u\|_{\mathcal Y_1}
    \leq \|u\|_{\mathcal Y_1}x^{-\overline{\beta}-1},
\]
yielding the second inequality in~\eqref{eq:Eweighted}
for $x\in [\frac 1 2, 1]$.
\end{proof}

\begin{lemma}\label{lem:cont_ueps}
Let $u^\varepsilon$ be given by~\eqref{ueps} for $|\varepsilon |\le \varepsilon_0$. Then
\begin{equation}\label{2042}
\lim_{\varepsilon \to 0}\|u^\varepsilon-u^0\|_{\mathcal Y_1}=0.
\end{equation}
\end{lemma}

\begin{proof}
We write $u_{\omega, \ve}=u^\ve (\omega, \cdot)$.
By~\eqref{conecondition} and~\eqref{eq:ss-density-bound}, for $j=0,1,2$ and $x\in [\frac 1 2, 1]$, we have
\[
    | u_{\omega,\varepsilon}^{(j)}(x)|
    \le Cx^{-\overline{\beta}-j}
    \le C2^{\overline{\beta}+j},
\]
where  $C>0$ is independent of $\omega, \varepsilon$ and $x$.
Consequently, there exists a constant $M>0$,
independent of $\varepsilon$, such that
\[
    \sup_{\omega\in\Omega}
    \|u_{\omega,\varepsilon}\|_{C^2[\frac 1 2, 1]}
    \leq M.
\]
Set
\[
    f_{\omega,\varepsilon}
    :=u_{\omega,\varepsilon}-u_{\omega,0}.
\]
By the preceding estimate, we have
\begin{equation}\label{eq:uniform-C2-bound}
    \sup_{\omega\in\Omega}
    \|f_{\omega,\varepsilon}\|_{C^2[\frac 1 2, 1]}
    \leq 2M.
\end{equation}
On the other hand, since
\[
    \|f_{\omega,\varepsilon}\|_{L^1[\frac 1 2, 1]}
    \leq
    \|h_{\omega,\varepsilon}
    -h_{\omega,0}\|_{L^1([0,1])},
\]
it follows from Theorem~\ref{statisticalstability} that
\begin{equation}\label{eq:uniform-L1-convergence}
    \sup_{\omega\in\Omega}
    \|f_{\omega,\varepsilon}\|_{L^1[\frac 1 2, 1]}
    \longrightarrow 0
\end{equation}
as $\varepsilon\to 0$.

Suppose that~\eqref{2042} does not hold.
Then there exist $\eta>0$ and a sequence
$(\varepsilon_k)_{k\geq 1}$ converging to zero
such that
\[
    \sup_{\omega\in\Omega}
    \|f_{\omega,\varepsilon_k}\|_{C^1[\frac 1 2, 1]}
    \geq 2\eta
\]
for every $k\geq 1$.
Hence, for every $k\geq 1$, we can choose
$\omega_k$ such that
\begin{equation}\label{eq:C1-lower-bound}
    \|f_k\|_{C^1[\frac 1 2, 1]}>\eta, \quad k\ge 1.,
\end{equation}
where 
\[
    f_k:=f_{\omega_k,\varepsilon_k}.
\]
 Moreover,
\begin{equation}\label{eq:C2-bound-fk}
    \|f_k\|_{C^2[\frac 1 2, 1]}\leq 2M,
\end{equation}
and, by \eqref{eq:uniform-L1-convergence},
\begin{equation}\label{eq:L1-convergence-fk}
    \|f_k\|_{L^1[\frac 1 2, 1]}\longrightarrow 0.
\end{equation}
By the compactness of the embedding
$
    C^2[\frac 1 2, 1]\hookrightarrow C^1[\frac 1 2, 1],
$
there is a subsequence $(f_{k_\ell})_\ell$ that converges to $f$ in $C^1[\frac 1 2, 1]$.
Using
\eqref{eq:L1-convergence-fk}
we obtain
\begin{align*}
    \|f\|_{L^1[\frac 12 ,1]}
    &\leq
    \|f-f_{k_\ell}\|_{L^1[\frac 1 2, 1]}
    +\|f_{k_\ell}\|_{L^1[\frac 1 2, 1]}\\
    &\leq
    \frac 1 2 \|f-f_{k_\ell}\|_{C^0[\frac 1 2, 1]}
    +\|f_{k_\ell}\|_{L^1[\frac 1 2, 1]}
    \longrightarrow 0.
\end{align*}
Therefore,
$
    \|f\|_{L^1[\frac 1 2, 1]}=0, $
and thus $f=0$. Consequently, 
\[
    \|f_{k_\ell}\|_{C^1[\frac 1 2, 1]}
    \longrightarrow 0,
\]
which contradicts \eqref{eq:C1-lower-bound}.

\end{proof}

\begin{lemma}\label{lem:cont_dot_op}
For $u\in \mathcal Y_2$ we have that 
\[
\lim_{\varepsilon \to 0}\|\dot{\mathcal{E}}_\varepsilon u-\dot{\mathcal{E}}_0 u\|_{L^\infty (\Omega; L^1[0, 1])}=0
\]
and 
\[
\lim_{\varepsilon \to 0}\|\dot{\mathcal{R}}_\varepsilon u-\dot{\mathcal{R}}_0u\|_{\mathcal Y_0}=0.
\]

\end{lemma}

\begin{proof}

Recall that, on $(0, \frac  1 2)$,
\[
    \dot {\mathcal E}_\varepsilon u=\sum_{n\geq 0}\dot K_{n,\varepsilon}u,
\]
whereas $\dot{\mathcal E}_\varepsilon u=0$ on $[\frac 1 2, 1]$. Furthermore,
\[
    \dot{\mathcal R}_\varepsilon u
    =
    \left.
        \sum_{n\geq 0}\dot K_{n,\varepsilon}u
    \right|_{[\frac 1 2, 1]}.
\]
It follows from Lemma~\ref{lem:operators} that  for every $N\geq 1$,
\begin{align*}
    &\left\|
        \sum_{n\geq N}
        (\dot K_{n, \varepsilon}-\dot K_{n,0})u
    \right\|_{L^\infty(\Omega; L^1(0, \frac 1 2))}\\
    &\qquad\leq
    \sum_{n\geq N}
    \left(
        \|\dot K_{n, \varepsilon}u\|_{L^\infty(\Omega; L^1(0, \frac 1 2))}
        +
        \|\dot K_{n,0}u\|_{L^\infty(\Omega;L^1(0, \frac 1 2))}
    \right)\\
    &\qquad\leq
    2C\|u\|_{\mathcal Y_1}\sum_{n\geq N}a_n,
\end{align*}
where
\[
    a_n=(n+1)^{-1/{\overline{\beta}}}(1+\log(n+1))^2.
\]
Similarly,
\begin{align*}
    \left\|
        \sum_{n\geq N}
        (\dot K_{n, \varepsilon}-\dot K_{n,0})u
    \right\|_{\mathcal Y_0}
    &\leq
    2C\|u\|_{\mathcal Y_2}
    \sum_{n\geq N}a_n.
\end{align*}
Since $\sum_{n=1}^\infty a_n <\infty$, 
it follows that the tails of both series can
be made arbitrarily small, uniformly with
respect to $\varepsilon$, by choosing $N$ sufficiently
large.

Hence, in order to establish the conclusions of the lemma
it suffices to prove that, for every fixed
$n\geq 0$,
\begin{equation}\label{eq:fixed-word-L1-continuity}
    \|(\dot K_{n, \varepsilon}-\dot K_{n,0})u\|
    _{L^\infty(\Omega;L^1(0, \frac 1 2))}
    \longrightarrow 0
\end{equation}
and
\begin{equation}\label{eq:fixed-word-C0-continuity}
    \|(\dot K_{n,\varepsilon}-\dot K_{n,0})u\|_{\mathcal Y_0}
    \longrightarrow 0
\end{equation}
as $\varepsilon \to 0$.

For $n=0$ there is nothing to prove since $\dot K_{0, \varepsilon}=0$ for every $\varepsilon$.
Fix $n\geq 1$ and $\eta\in(0,1/2)$.
For $\boldsymbol{\gamma}
=(\gamma_1,\ldots,\gamma_n)\in[\underline{\beta}, \overline{\beta}]^n$,
introduce the function
\[
    Z_n(\boldsymbol{\gamma},x)
    :=
    (g_{\gamma_n}\circ\ldots\circ
    g_{\gamma_1})(x).
\]
Furthermore, set
\[
    \boldsymbol{\gamma}_{\omega, \varepsilon}
    :=
    \bigl(
        \beta_\varepsilon(\sigma^{-1}\omega),
        \ldots,
        \beta_\varepsilon(\sigma^{-n}\omega)
    \bigr)
\]
and
\[
    \boldsymbol{d}_\omega
    :=
    \bigl(
        \delta(\sigma^{-1}\omega),
        \ldots,
        \delta(\sigma^{-n}\omega)
    \bigr).
\]
By the definition of $\beta_\ve$, we have
\[
    \boldsymbol{\gamma}_{\omega, \varepsilon}
    =
    \boldsymbol{\gamma}_{\omega,0}
    +\varepsilon\boldsymbol{d}_\omega.
\]
Observe that 
\[
    z_{\omega,n,\varepsilon}(x)
    =
    Z_n(\boldsymbol{\gamma}_{\omega,\varepsilon},x).
\]
Recall that $g_\gamma$ is the inverse of
\[
    \ell_\gamma(y)=y(1+(2y)^\gamma).
\]
For $y>0$, the map
$(\gamma,y)\mapsto\ell_\gamma(y)$ is smooth.
Moreover,
\[
    \partial_y\ell_\gamma(y)
    =
    1+(1+\gamma)(2y)^\gamma>0.
\]
Thus, by the implicit function theorem,
$(\gamma,x)\mapsto g_\gamma(x)$ is smooth
away from $x=0$.

Since $n$ is fixed, it follows that
$Z_n(\boldsymbol{\gamma},x)$ depends smoothly
on $\boldsymbol{\gamma}$ and $x$ for
$x>0$. In particular, the functions
\[
    Z_n,\qquad
    \partial_x Z_n,\qquad
    \partial_{\gamma_j}Z_n,\qquad
    \partial_{\gamma_j}\partial_x Z_n,
    \qquad j=1,\ldots,n,
\]
are continuous on the compact set
$
    [\underline{\beta}, \overline{\beta}]^n\times[\eta,1].
$
Consequently, all these functions are uniformly
continuous on this set.
This implies that 
\begin{equation}\label{eq:zn-uniform-continuity}
    \sup_{\omega\in\Omega}
    \sup_{x\in[\eta,1]}
    |z_{\omega,n,\varepsilon}(x)-z_{\omega,n,0}(x)|
    \longrightarrow 0
\end{equation}
and
\begin{equation}\label{eq:zn-prime-uniform-continuity}
    \sup_{\omega\in\Omega}
    \sup_{x\in[\eta,1]}
    |z_{\omega,n,\varepsilon}'(x)-z_{\omega,n,0}'(x)|
    \longrightarrow 0
\end{equation}
as $\varepsilon\to 0$.

We next consider the parameter derivatives.
By the chain rule,
\[
    \dot z_{\omega,n,\varepsilon}(x)
    =
    \sum_{j=1}^n
    \partial_{\gamma_j}Z_n
    (\boldsymbol{\gamma}_{\omega, \varepsilon},x)
    \delta(\sigma^{-j}\omega).
\]
Similarly,
\[
    \dot z_{\omega,n, \varepsilon}'(x)
    =
    \sum_{j=1}^n
    \partial_{\gamma_j}\partial_x Z_n
    (\boldsymbol{\gamma}_{\omega, \varepsilon},x)
    \delta(\sigma^{-j}\omega).
\]
Consequently,
\[
    |\dot z_{\omega,n, \varepsilon}(x)
    -\dot z_{\omega,n,0}(x)|
    \leq
    \sum_{j=1}^n
    \bigl|
        \partial_{\gamma_j}Z_n
        (\boldsymbol{\gamma}_{\omega, \varepsilon},x)
        -
        \partial_{\gamma_j}Z_n
        (\boldsymbol{\gamma}_{\omega,0},x)
    \bigr|.
\]
Hence, 
\begin{equation}\label{eq:dot-zn-uniform-continuity}
    \sup_{\omega\in\Omega}
    \sup_{x\in[\eta,1]}
    |\dot z_{\omega,n, \varepsilon}(x)
    -\dot z_{\omega,n,0}(x)|
    \longrightarrow 0, \quad  \text{when $\varepsilon \to 0$.}
\end{equation}
Similarly, \begin{equation}\label{eq:dot-zn-prime-uniform-continuity}
    \sup_{\omega\in\Omega}
    \sup_{x\in[\eta,1]}
    |\dot z_{\omega,n, \varepsilon}'(x)
    -\dot z_{\omega,n,0}'(x)|
    \longrightarrow 0, \quad \text{when $\varepsilon \to 0$.}
\end{equation}

Next, writing 
\[
    y_{\omega,n,\ve}(x)
    :=
    \frac{1+z_{\omega,n,\ve}(x)}{2},
\]
it follows from \eqref{eq:zn-uniform-continuity}
that
\[   \sup_{\omega\in\Omega}
    \sup_{x\in[\eta,1]}
    |y_{\omega,n,\ve}(x)-y_{\omega,n,0}(x)|
    \longrightarrow 0 \quad \text{as $\ve \to 0$.}
\]
Since $u\in \mathcal Y_2$,
\begin{equation}\label{eq:U-composition-continuity}
    \sup_{\omega\in\Omega}
    \sup_{x\in[\eta,1]}
    |u_{\sigma^{-(n+1)}\omega}(y_{\omega,n,\varepsilon}(x))
    -u_{\sigma^{-(n+1)}\omega}(y_{\omega,n,0}(x))|
    \longrightarrow 0
\end{equation}
and
\begin{equation}\label{eq:U-prime-composition-continuity}
    \sup_{\omega\in\Omega}
    \sup_{x\in[\eta,1]}
    |u_{\sigma^{-(n+1)}\omega}'(y_{\omega,n,\varepsilon}(x))
    -u_{\sigma^{-(n+1)}\omega}'(y_{\omega,n,0}(x))|
    \longrightarrow 0,
\end{equation}
as $\varepsilon \to 0$.
Combining \eqref{eq:Kdot},
\eqref{eq:zn-prime-uniform-continuity},
\eqref{eq:dot-zn-uniform-continuity},
\eqref{eq:dot-zn-prime-uniform-continuity},
\eqref{eq:U-composition-continuity}, and
\eqref{eq:U-prime-composition-continuity},
we conclude that
\begin{equation}\label{eq:fixed-word-away-from-zero}
    \sup_{\omega\in\Omega}
    \sup_{x\in[\eta,1]}
    |(\dot K_{n,\varepsilon}u)_\omega(x)
    -(\dot K_{n,0}u)_\omega(x)|
    \longrightarrow 0
\end{equation}
as $\varepsilon\to 0$.
Since $[\frac 1 2, 1]\subset[\eta,1]$, this immediately
establishes
\eqref{eq:fixed-word-C0-continuity}.

It remains to establish
\eqref{eq:fixed-word-L1-continuity}.
By~\eqref{eq:Kdot}, we have
\[
    |(\dot K_{n, \varepsilon}u)_\omega(x)|
    \leq
    \frac12 z_{\omega,n,\varepsilon}'(x)
    |M_{\omega,n,\varepsilon}(x)|\|u\|_{\mathcal Y_2}+
    \frac14 z_{\omega,n, \varepsilon}'(x)
    |\dot z_{\omega,n,\varepsilon}(x)|
    \|u\|_{\mathcal Y_2}.
\]
Hence, it follows from Lemma~\ref{lem:zn_estimates} that 
\[
    |(\dot K_{n, \varepsilon}u)_\omega(x)|
\leq
    C\|u\|_{\mathcal Y_2}\Lambda_n(x)^2.
\]
Since 
\[
    \Lambda_n(x)
    \leq
    (1+\log(n+1))(1+|\log x|),
\]
 there exists a constant $C_n>0$,
independent of $\omega$, $\varepsilon$ and $x$, such that
\begin{equation}\label{eq:fixed-word-integrable-majorant}
    |(\dot K_{n,\varepsilon}u)_\omega(x)|
    \leq
    C_n\|u\|_{\mathcal Y_2}(1+|\log x|)^2.
\end{equation}
The function
\[
    x\mapsto (1+|\log x|)^2
\]
is integrable on $(0,1/2)$. In particular,
\[
    \int_0^\eta(1+|\log x|)^2\,dx
    \longrightarrow 0, \quad \text{as $\eta\to 0^+$.
}
\]
Using \eqref{eq:fixed-word-integrable-majorant}
for both $\varepsilon$ and $0$, we obtain
\[
    \sup_{\omega\in\Omega}
    \int_0^\eta
    |(\dot K_{n,\varepsilon}u)_\omega(x)
    -(\dot K_{n,0}u)_\omega(x)|\,dx\\
    \leq
    2C_n\|u\|_{\mathcal Y_2}
    \int_0^\eta(1+|\log x|)^2\,dx.
\]
The right-hand side can be made arbitrarily
small by choosing $\eta>0$ sufficiently small,
uniformly with respect to $\varepsilon$.
On the other hand, by
\eqref{eq:fixed-word-away-from-zero}, we have
\[
\sup_{\omega\in\Omega}
    \int_\eta^{1/2}
    |(\dot K_{n,\varepsilon}u)_\omega(x)
    -(\dot K_{n,0}u)_\omega(x)|\,dx\\
\longrightarrow 0 \quad \text{as $\varepsilon\to 0$,}
\] for every fixed $\eta>0$.
Combining the preceding two conclusions, we
get that
\[
    \limsup_{\varepsilon\to 0}
    \|(\dot K_{n,\varepsilon}-\dot K_{n,0})u\|
    _{L^\infty(\Omega;L^1(0, \frac 1 2))}\\
    \leq
    2C_n\|u\|_{\mathcal Y_2}
    \int_0^\eta(1+|\log x|)^2\,dx.
\]
Since $\eta>0$ is arbitrary, letting
$\eta\to 0^+$ establishes
\eqref{eq:fixed-word-L1-continuity}. The proof of the lemma is completed.

\end{proof}

\begin{lemma}\label{LEM14} Let $u^\ve$ be defined as in \eqref{ueps}. Then
\begin{align}\label{eq:diff_e}
\lim_{\ve \to 0}	\biggl\Vert   \frac{( \mathcal{E}_\ve - \mathcal{E}_0 ) u^\ve }{\ve} - \dot{\mathcal{E}}_0 u^0   
	\biggr\Vert_{ L^\infty( \Omega; L^1[0,1] ) } = 0
\end{align}
and 
\begin{align}\label{eq:diff_r}
	\lim_{\ve \to 0}	\biggl\Vert   \frac{( \mathcal{R}_\ve - \mathcal{R}_0 ) u^\ve }{\ve} - \dot{\mathcal{R}}_0 u^0   
	\biggr\Vert_{ L^\infty( \Omega; L^1[\frac 1 2, 1] ) } = 0.
\end{align}
Moreover,
\begin{align}\label{eq:diff_r_bound}
	\sup_{0 < |\ve| \le \ve_0} \biggl\Vert \frac{( \mathcal{R}_\ve - \mathcal{R}_0 ) u^\ve }{\ve}  
	\biggr\Vert_{  \mathcal{Y}_1 } < \infty.
\end{align}
\end{lemma}

\begin{proof} By the fundamental theorem of calculus, for $x \in (0,1]$, $\omega \in \Omega$ and $|\ve| \le \ve_0$ we have
\begin{align}\label{eq:fund}
\frac{ ( ( \mathcal{E}_\ve - \mathcal{E}_0 ) u^\ve)_\omega(x) }{\ve} = \frac{1}{\ve} \int_0^\ve 
( \dot{\mathcal{E}}_t u^\ve)_\omega(x)  \, dt.
\end{align}
Therefore, using \eqref{eq:unif_op_norms} we obtain
\begin{align*}
\biggl\Vert   \frac{( \mathcal{E}_\ve - \mathcal{E}_0 ) u^\ve }{\ve} - \frac{( \mathcal{E}_\ve - \mathcal{E}_0 ) u^0 }{\ve}
\biggr\Vert_{ L^\infty( \Omega; L^1[0,1] ) }  \le C \Vert u^\ve - u^0 \Vert_{\mathcal{Y}_1}.
\end{align*}
Further, using \eqref{eq:fund} we see that 
\begin{align*}
	\biggl\Vert   \frac{( \mathcal{E}_\ve - \mathcal{E}_0 ) u^0 }{\ve} - 
	\dot{\mathcal{E}}_0 u^0 
	\biggr\Vert_{ L^\infty( \Omega; L^1(0,1] ) } \le  \frac{1}{\ve} \int_0^\ve \Vert  \dot{\mathcal{E}}_t u^0  - \dot{\mathcal{E}}_0 u^0   \Vert_{ L^\infty( \Omega; L^1[0,1] ) } \, dt.
\end{align*}
Consequently, \eqref{eq:diff_e} follows by Lemma \ref{lem:cont_ueps}
and the first part of Lemma
\ref{lem:cont_dot_op}.
By a similar argument
and the second part of Lemma \ref{lem:cont_dot_op},
also \eqref{eq:diff_r} and \eqref{eq:diff_r_bound} hold.
\end{proof}
\subsection{Proof of Theorem~\ref{thm:lr}}
We are now in a position to complete the proof of Theorem~\ref{thm:lr}. Let $u^\varepsilon$ and $h^\varepsilon$ be given by~\eqref{ueps} and~\eqref{heps}, respectively. Set
\[
d^\varepsilon:=\frac{1}{\varepsilon}(h^\varepsilon-h^0) \quad \text{and} \quad v^\varepsilon:=\frac{1}{\varepsilon}(u^\varepsilon-u^0).
\]
Moreover, let
\[
W^\varepsilon:=\frac{1}{\varepsilon}(( \mathcal{E}_\ve - \mathcal{E}_0 ) u^\ve) \quad \text{and} \quad V^\varepsilon:=\frac{1}{\varepsilon}(( \mathcal{R}_\ve - \mathcal{R}_0 ) u^\ve).
\]
By~\eqref{twoeq},
\[
d^\varepsilon=\mathcal E_0v^\varepsilon+W^\varepsilon \quad \text{and} \quad v^\varepsilon-\mathcal R_0v^\ve=V^\ve.
\]
Thus, it follows from Lemma~\ref{L8} that 
\begin{equation}\label{1448}
(d_\omega^\ve-W_\omega^\ve)-\cL_{\sigma^{-1}\omega, 0}(d_{\sigma^{-1}\omega}^\ve-W_{\sigma^{-1}\omega}^\ve)=\mathbf 1_{[\frac 1 2, 1]}V_\omega^\ve, \quad \omega \in \Omega.
\end{equation}
Set \begin{equation}\label{aux1}S_\ve(\omega):=\int_0^1 W_\omega^\ve \, dx.\end{equation} By integrating~\eqref{1448}, we obtain that 
\begin{equation}\label{aux2}
\int_{\frac 1 2}^1 V_\omega^\ve \, dx=\int_0^1 \mathbf 1_{[\frac 1 2, 1]}V_\omega^\ve\, dx=S_\ve(\sigma^{-1}\omega)-S_\ve (\omega),
\end{equation}
since $\int_0^1d_\omega^\ve \, dx=0$. Furthermore, set
\begin{equation}\label{CF}
C_\omega^\ve:=W_\omega^\ve-S_\ve(\omega) \quad \text{and} \quad F_\omega^\ve:=\mathbf 1_{[\frac 1 2, 1]}V_\omega^\ve+S_\ve(\omega)-S_\ve(\sigma^{-1}\omega)\mathcal L_{\sigma^{-1}\omega, 0}\mathbf 1.
\end{equation}
It follows from~\eqref{aux1} and~\eqref{aux2} that 
\[
\int_0^1 C_\omega^\ve \, dx=\int_0^1 F_\omega^\ve \, dx=0.
\]
In addition, \eqref{1448} implies that
\begin{equation}\label{YF}
Y_\omega^\ve-\mathcal L_{\sigma^{-1}\omega, 0}Y_{\sigma^{-1}\omega}^\ve=F_\omega^\ve, \quad \text{where $Y_\omega^\ve:=d_\omega^\ve-C_\omega^\ve$.}
\end{equation}
By~\eqref{eq:unif_op_norms} and~\eqref{eq:fund},
\[|S_\varepsilon(\omega)|\le \|W_\omega^\varepsilon\|_{L^1[0, 1]}\le\sup_{|t|\le\varepsilon_0}\|\dot {\mathcal E}_t\|_{\mathcal Y_1\to L^\infty(\Omega;L^1)}\|u^\varepsilon\|_{\mathcal Y_1}\le C.\]
In addition,  there is $D>0$ independent of $\omega$, $\varepsilon$ and $x$ such that 
\[
|F_\omega^\ve (x)|\le D \quad \text{and} \quad |\partial_x F_\omega^{\ve}(x)|\le \frac Dx
\]
on both $(0, \frac 1 2)$ and $[\frac 1 2, 1]$.
It follows from Lemma~\ref{LEM7} applied for $s=0$ that for $n\in \mathbb N_0$,
\begin{equation}\label{1540}
\sup_{\omega \in \Omega}\|\mathcal L_{\omega, 0}^n F_\omega^\ve\|_{L^1[0, 1]}\le C(n+1)^{-1/\overline{\beta}},
\end{equation}
where $C>0$ is independent of $\varepsilon$ and $n$. Iterating~\eqref{YF} we get that for each $N\in \mathbb N$,
\[
Y_\omega^\ve=\sum_{j=0}^{N-1}\cL_{\sigma^{-j}\omega, 0}^j F_{\sigma^{-j}\omega}^\ve+\mathcal L_{\sigma^{-N}\omega, 0}^NY_{\sigma^{-N}\omega}^\ve.
\]
By~\eqref{eq:Eweighted} we see that for each $\ve$, there is $K_\ve >0$ such that 
\[
|Y_\omega^\ve(x)|\le K_\ve x^{-\overline{\beta}} \quad \text{and} \quad |\partial_x Y_\omega^\ve(x)|\le K_\ve x^{-\overline{\beta}-1}.
\]
Consequently, by Lemma~~\ref{LEM7} applied to $s=\overline{\beta}$ one can deduce that for each $\ve$,
\[
\lim_{N\to \infty}\|\mathcal L_{\sigma^{-N}\omega, 0}^NY_{\sigma^{-N}\omega}^\ve\|_{L^1[0, 1]}=0.
\]
Therefore,
\[
Y_\omega^\ve=\sum_{n=0}^{\infty}\cL_{\sigma^{-n}\omega, 0}^n F_{\sigma^{-n}\omega}^\ve,
\]
and
\begin{equation}\label{2026}
d_\omega^\ve=C_\omega^\ve+\sum_{n=0}^{\infty}\cL_{\sigma^{-n}\omega, 0}^n F_{\sigma^{-n}\omega}^\ve \quad \text{in $L^1[0, 1]$.}
\end{equation}
Set
\[
W_\omega:= \dot{\mathcal{E}}_0 u^0  \quad \text{and} \quad V_\omega:=\dot{\mathcal{R}}_0 u^0, \quad \omega \in \Omega.
\]
In addition, let $S(\omega)$, $C_\omega$ and $F_\omega$ be defined as in~\eqref{aux1} and~\eqref{CF} by replacing $W_\omega^\ve$ with $W_\omega$, $V_\omega^\ve$ with $V_\omega$ and $S_\ve (\omega)$ with $S(\omega)$. It follows from Lemma~\ref{LEM14} that
\[
\sup_{\omega \in \Omega}\|C_\omega^\ve -C_\omega\|_{L^1[0, 1]}\to 0 \quad \text{and} \quad \sup_{\omega \in \Omega}\|F_\omega^\ve-F_\omega\|_{L^1[0, 1]}\to 0,
\]
as $\varepsilon \to 0$. This together with~\eqref{1540} ensures that we can pass to the limit when $\varepsilon \to 0$ in~\eqref{2026} yielding that the conclusion of Theorem~\ref{thm:lr} holds with 
\[
\hat h_\omega=C_\omega+\sum_{n=0}^{\infty}\cL_{\sigma^{-n}\omega, 0}^n F_{\sigma^{-n}\omega}.
\]
\section*{Statement of AI use}
The authors formulated the research problem. In developing the proofs, they used GPT-6.2 Plus to
explore possible approaches and assist with mathematical arguments. The authors critically evaluated the suggestions, revised the arguments, and verified the proofs presented
in the final manuscript. They take full responsibility for the mathematical content of the
paper.

	\section*{Acknowledgements}  
D.D has been funded by the project  European Union – NextGenerationEU-StatDin-
MatAn-uniri-iz-25-108.
J.L was supported by JSPS via the project LEADER.

\end{document}